\documentclass[11pt,letterpaper]{article}
\usepackage[margin=1.1in,top=1.05in,bottom=1.05in,
            headheight=15pt,headsep=16pt,footskip=30pt]{geometry}
\usepackage[T1]{fontenc}
\usepackage{newpxtext}
\usepackage{amsmath,amsthm}
\usepackage{newpxmath}
\usepackage{microtype}
\usepackage{xcolor,fancyhdr,titlesec}
\usepackage{tikz,caption}
\definecolor{ink}{HTML}{162D3D}
\definecolor{accent}{HTML}{165E60}
\usepackage[colorlinks,linkcolor=accent,citecolor=accent,urlcolor=accent,
            bookmarksnumbered]{hyperref}
\renewcommand{\sectionmark}[1]{}
\renewcommand{\subsectionmark}[1]{}
\makeatletter
\newcommand{\paperpart}[1]{%
  \part{#1}\def\@currentlabelname{#1}%
  \markright{Part~\thepart\enspace\textperiodcentered\enspace #1}}
\makeatother
\titleformat{\part}[display]
  {\thispagestyle{plain}\centering\color{ink}\normalfont\huge}
  {\large\color{accent}\textls[150]{\scshape Part \thepart}}{5pt}{}
  [\vspace{4pt}\color{accent}\rule{3em}{0.65pt}]
\titlespacing*{\part}{0pt}{0pt}{18pt}
\titleformat{\section}[hang]{\color{ink}\Large\bfseries}
  {\color{accent}\thesection}{0.65em}{}
\titleformat{\subsection}[hang]{\color{ink}\large\bfseries}
  {\color{accent}\thesubsection}{0.65em}{}
\titlespacing*{\section}{0pt}{3ex plus .8ex minus .4ex}{1.3ex}
\titlespacing*{\subsection}{0pt}{2.3ex plus .5ex minus .3ex}{.9ex}
\titlespacing*{\paragraph}{0pt}{1.8ex plus .5ex minus .3ex}{.65em}
\makeatletter
\renewcommand*{\l@section}{\@dottedtocline{1}{0em}{1.9em}}
\makeatother

\newtheoremstyle{result}{9pt plus 2pt}{9pt plus 2pt}
  {\itshape}{}{\bfseries\color{accent}}{.}{.55em}{}
\theoremstyle{result}
\newtheorem{theorem}{Theorem}[section]
\newtheorem{lemma}[theorem]{Lemma}
\newtheorem{prop}[theorem]{Proposition}
\numberwithin{equation}{section}

\newtheorem{corollary}[theorem]{Corollary}
\newtheoremstyle{upright}{9pt plus 2pt}{9pt plus 2pt}
  {\normalfont}{}{\bfseries\color{accent}}{.}{.55em}{}
\theoremstyle{upright}
\newtheorem{definition}[theorem]{Definition}
\newtheorem{remark}[theorem]{Remark}
\newtheorem{question}[theorem]{Question}

\newenvironment{properties}
  {\begin{enumerate}%
   }
  {\end{enumerate}}
\newenvironment{assertions}
  {\begin{enumerate}%
   }
  {\end{enumerate}}
\renewcommand{\thepart}{\Roman{part}}
\renewcommand{\Re}{\operatorname{Re}}

\newcommand{\D}{\mathbb D}
\newcommand{\C}{\mathbb C}
\newcommand{\clD}{\overline{\mathbb D}}
\newcommand{\norm}[2]{\left\|#1\right\|_{#2}}
\newcommand{\rot}[1]{e^{2\pi i #1}}
\newcommand{\id}{\mathrm{id}}
\newcommand{\step}[1]{\par\medskip\noindent{\color{ink}\bfseries #1.}\enspace}
\newcommand{\T}{\mathbb T}
\newcommand{\Om}{\Omega}
\newcommand{\rad}{\mathcal R}
\newcommand{\bO}{\overline{\Omega}}
\newcommand{\Cyl}{\mathbb R/\mathbb Z}
\newcommand{\ee}{\mathbf e}
\newcommand{\ii}{\mathrm i}
\newcommand{\loword}{\underline{\rho}}
\allowdisplaybreaks[1]
\title{Rotation numbers of Siegel disks\\
  and the growth of entire functions}
\author{Lukas Geyer}
\date{}
\hypersetup{
  pdftitle={Rotation numbers of Siegel disks and the growth of entire functions},
  pdfauthor={Lukas Geyer},
  pdfkeywords={Siegel disks, access to infinity, Brjuno condition, entire functions, lower order,
    quasiconformal surgery, small divisors}
}

\makeatletter
\renewcommand{\maketitle}{%
  \thispagestyle{empty}
  \begin{center}
    \vspace*{1.5\baselineskip}
    {\color{ink}\fontsize{18}{23}\selectfont\@title\par}
    \vspace{18pt}
    {\large\scshape\textls[100]{\@author}\par}
    \vspace{8pt}
    {\color{accent}\rule{3.5em}{.65pt}\par}
  \end{center}}
\makeatother
\renewenvironment{abstract}
  {\begin{quotation}\noindent
   {\color{accent}\scshape\textls[100]{Abstract}}\par\smallskip\noindent\ignorespaces}
  {\end{quotation}}
\begin{document}
\maketitle
\begin{abstract}
We show that every irrational number is the rotation number of a Siegel
disk of a transcendental entire function from which infinity is accessible.
The function can be chosen without critical points, and the access to
infinity is along an internal ray of the disk. This answers a question of
Bergweiler and shows that the Brjuno condition, which is necessary for
nonlinear polynomials and transcendental entire functions with finitely many
singular values, is not necessary for general entire functions.
Furthermore, it provides new examples of transcendental Siegel disks with
access to infinity, complementing the recent accessibility result for bounded
type rotation numbers in the exponential family by Fu, Yang and Zhang.
Building on classical results by Cremer, we also study how the growth of an
entire function restricts the rotation numbers of its Siegel disks, and
construct examples with controlled growth along a sequence of radii.
The functions are constructed as limits of quasiconformal surgeries, whose
dilatation is controlled by stopping orbits when they leave a bounded domain.
\end{abstract}

\begin{quote}
\small
\textbf{\color{ink}Keywords.} Siegel disks, access to infinity, Brjuno condition, entire functions,
lower order, quasiconformal surgery, small divisors.

\textbf{\color{ink}2020 Mathematics Subject Classification.} Primary 37F50.
Secondary 37F10, 30D20.
\end{quote}

\clearpage
\begingroup
\linespread{1.075}\selectfont
\hypersetup{linkcolor=ink}
\pdfbookmark[1]{Contents}{contents}
\tableofcontents
\endgroup

\markright{Introduction}
\section{Introduction}\label{intro}

Walter Bergweiler asked whether there is an irrational rotation number
for which no nonlinear entire function can have an invariant Siegel disk. He posed
this question at Oberwolfach in 1999 \cite[p.~19]{Bergweiler} and also
raised it in personal conversations and seminar talks. We show that
every irrational rotation number occurs, even if we require the function
to have no critical points and infinity to be accessible from the
Siegel disk. In particular, the Brjuno condition is not necessary for
entire functions.

\subsection{Which rotation numbers occur?}

We place the fixed point at the origin. Let $\alpha\in(0,1)$ be
irrational and put $\lambda=\rot{\alpha}$. An entire function $f$
with $f(0)=0$ and $f'(0)=\lambda$ is \emph{linearizable} at $0$ if
\begin{equation}\label{conjugacy}
 f(h(w))=h(\lambda w),\qquad h(0)=0,\qquad h'(0)\ne0
\end{equation}
for some holomorphic germ $h$. We say that $f$ \emph{realizes}
$\alpha$ if it is nonlinear and linearizable at $0$ with this multiplier.
The maximal rotation domain about $0$ is then a Siegel disk.
We call $h$ \emph{normalized} if $h'(0)=1$. The normalized germ is
unique, since any change of linearizing coordinate commutes with the
irrational rotation and is therefore linear.

For a local germ one can prescribe $\alpha$ simply by choosing $h$ and
defining $f$ by \eqref{conjugacy}. Even on a domain containing the
closure of the Siegel disk, there is considerable freedom.
Ch\'eritat \cite{Cheritat} constructed univalent maps on plane domains
with relatively compact Siegel disks whose boundaries are indecomposable
continua. For nonlinear polynomials, a small-divisor condition
characterizes the possible rotation numbers.
Let $p_n/q_n$ be the convergents of the continued fraction
$\alpha=[0;a_1,a_2,\ldots]$, with $q_0=1$. The Brjuno condition
\begin{equation}\label{brjuno}
 \sum_{n\ge0}\frac{\log q_{n+1}}{q_n}<\infty
\end{equation}
suffices for every holomorphic germ with multiplier $\lambda$
\cite{Russmann,Brjuno}. It is necessary for quadratic polynomials by
a theorem of Yoccoz \cite{Yoccoz}, and for all polynomials of degree at
least two by a theorem of Dudko, Luo and Zhang
\cite[Theorem~I]{DudkoLuoZhang}, who use a reduction of Buff, Ch\'eritat
and Roesch \cite{BuffCheritatRoesch}. It is also necessary for rational
maps of degree at least two and for transcendental meromorphic functions
with finitely many singular values \cite[Theorem~1.1]{Geyer}. The
problem goes back to Cremer \cite{Cremer1928,Cremer1938} and Siegel
\cite{Siegel}. We refer to the introduction of \cite{Geyer} for its history
and for earlier results on specific classes of entire functions
\cite{GeyerEntire,ok,KisakaNaba}.

Yoccoz and Herman asked whether a Siegel disk of a rational map
must have a Brjuno rotation number, and what happens for nonlinear
entire functions \cite[Problem~2.83(a)]{HaymanLingham}. Yang and Zhang
\cite[p.~2]{YangZhang} state a positive answer for transcendental entire
functions as a conjecture and attribute it to Brannan and Hayman
\cite[p.~16]{BrannanHayman}. Dudko, Luo and Zhang
\cite[\S1.8.3]{DudkoLuoZhang} also ask whether the Brjuno condition is
necessary for transcendental entire functions without further
restrictions. The following theorem shows that the answer is negative
for every non-Brjuno number. It also answers Bergweiler's question, since
no irrational number is excluded.

An \emph{internal ray} of a Siegel disk $\Delta$ centered at $0$ is a
curve $r\mapsto h(r\zeta)$, $0\le r<1$, where $h\colon\D\to\Delta$ is a
conformal isomorphism fixing $0$ and $|\zeta|=1$.

\begin{theorem}[Prescribed rotation number]\label{thm}
Every irrational $\alpha$ is realized by a transcendental entire function
$f$ with $f'(z)\ne0$ for all $z\in\C$. We can choose $f$ so that its
Siegel disk at $0$ is unbounded and has an internal ray tending to infinity.
\end{theorem}

For instance, take $a_{n+1}=\lceil\exp(q_n^2)\rceil$ for every $n\ge0$.
Each term of \eqref{brjuno} is then at least $q_n$. Theorem~\ref{thm}
applies however rapidly we make the partial quotients grow.

For a non-Brjuno angle the functions in Theorem~\ref{thm} are exceptional in
the following sense. Let $f$ be an entire function with $f(0)=0$ and
$f'(0)=\lambda$. P\'erez-Marco proved that, if $\alpha$ is not a Brjuno
number, then $f(z)+tz^2$ is linearizable at $0$ only for $t$ in a polar
subset of $\C$ \cite[Corollary~3]{PerezMarcoTotal}. If $f$ is one of the
functions in Theorem~\ref{thm}, then this set contains $t=0$.

\subsection{The escape argument}\label{escape}

The following observation makes Theorem~\ref{thm} possible.
Let $\Om$ be a rotation domain of a holomorphic map $F$ defined near
$\bO$, with rotation number $\alpha$. We can approximate $F$ there by an
entire function $P$, but $P$ need not have a rotation domain. We
restore it by interpolation. Let $Q$ be equal to $F$ near $\bO$ and to
$P$ away from it, with a transition in a thin collar around
$\partial\Om$. Then $Q$ has the old rotation on $\Om$ and is holomorphic
outside the collar. Now let $B$ be the domain on which we want the new
map, and suppose that an arc of $\partial\Om$ lies outside $\overline B$.
Orbits in the collar follow the rotation, and every orbit of the rotation
is dense. Hence they leave $B$ after at most $M$ steps, and there we stop
them. Pulling back the standard conformal structure along stopped orbits
gives an invariant structure of dilatation at most $K(Q)^M$. This
tends to one as $P$ approaches $F$, since $M$ depends only on $\alpha$
and on the arc. After straightening we have a holomorphic map near
$\overline B$ with a rotation domain of exactly the same rotation number.
The arithmetic of $\alpha$ plays no role.

To repeat the step on larger domains, an arc of $\partial\Om$ must also
lie outside the next domain. In Part~\ref{part:rotation} we therefore
first let thin protrusions grow out of $\Om$. As long as they are
inside $B$, the conjugacy equation forces each protrusion to be the image
of the previous one. We attach them at the points of a finite orbit
segment of the rotation. The last point of the segment and the
predecessor of its first point lie on an arc of $\partial\Om$ that is
already outside $\overline B$. So the first protrusion needs no
predecessor and the last one no successor. The others are led along
$\partial\Om$ to the exterior arcs from the previous step, where they are
free to leave.

\subsection{Access to infinity}

In Theorem~\ref{thm} we construct nested angular intervals to obtain
$h(r\zeta)\to\infty$ as $r\uparrow1$ for one direction $\zeta$.
The limit then holds in each direction $\lambda^{-k}\zeta$, $k\ge0$,
by \eqref{conjugacy}, since $f^k$ maps bounded sets to bounded sets.
Thus the directions are dense. By Baker and Dom\'inguez
\cite[Corollary~1.3]{BD}, both $\partial\Delta$ and the Julia set of $f$
are disconnected in the plane.

For the exponential family $E_\lambda(z)=\lambda(e^z-1)$,
Herman \cite{Herman} proved that the Siegel disk at $0$ is unbounded
when $\alpha$ is Diophantine. Whenever it is unbounded, the omitted
value $-\lambda$ lies on its boundary. This was proved by Rempe
\cite{Boundary} and independently by Buff and Fagella
(see \cite{Periodic}). For other angles the disk can be bounded
with smooth boundary \cite{Smooth,Everywhere}.

Baker and Dom\'inguez \cite[p.~439]{BD} asked whether infinity can be
accessible from an invariant Siegel disk in the exponential family.
Rempe \cite[Conjecture~7.3.2]{RempeThesis} conjectured this for the
golden mean. See also Bergweiler, Fagella and Rempe-Gillen
\cite[p.~816, Remark~2]{BFR}. Fu, Yang and Zhang
\cite[Theorems~A and~B]{FYZ} proved that for rotation numbers of
bounded type the omitted value is accessible from the disk and
there are two internal rays along which the real part tends to
$-\infty$ and $+\infty$, respectively.

Theorem~\ref{thm} provides new examples of transcendental entire functions
with invariant Siegel disks from which infinity is accessible, now for
every irrational rotation number, including non-Brjuno numbers. Here we
allow the entire function to vary with the prescribed angle. For a
non-Brjuno angle it must have infinitely many singular values
\cite[Theorem~1.1]{Geyer}.

\subsection{Growth and the Brjuno condition}

As Bergweiler \cite[p.~19]{Bergweiler} pointed out, Cremer had already
found obstructions to linearization for entire functions of finite
order \cite{Cremer1932} (see also \cite[p.~576]{Cremer1938}) and for
arbitrary prescribed growth bounds \cite{Cremer1948}. Put
$M(r,f)=\max_{|z|=r}|f(z)|$ and write
\[
 \rho(f)=\limsup_{r\to\infty}\frac{\log\log M(r,f)}{\log r},
 \qquad
 \loword(f)=\liminf_{r\to\infty}\frac{\log\log M(r,f)}{\log r}
\]
for the order and lower order, respectively.

\begin{theorem}[Growth restrictions]\label{negative}
The following assertions hold for nonlinear entire functions.
\begin{assertions}
\item\label{neg:meagre} \textup{(Consequence of Cremer \cite[p.~186]{Cremer1948})}
For every fixed $\Psi\colon[1,\infty)\to(0,\infty)$ the angles
realized by maps with $M(r,f)\le\Psi(r)$ for all sufficiently large $r$
form a meagre set in $(0,1)$. In particular the angles realized by maps
of finite order form a meagre set.
\item\label{neg:half} If $f$ realizes $\alpha$ and either $\alpha$ is non-Brjuno
or the Siegel disk at $0$ is unbounded, then
\begin{equation}\label{half}
 \liminf_{r\to\infty}\frac{\log M(r,f)}{\sqrt r}>0.
\end{equation}
In particular $\loword(f)\ge 1/2$.
\item\label{neg:critical} If $f$ realizes a non-Brjuno angle and has only finitely
many critical points, then $\loword(f)=\infty$.
\end{assertions}
\end{theorem}

Baker \cite[Theorem~1]{Baker1981} proved that \eqref{half} with
$\limsup$ in place of $\liminf$ holds for every transcendental entire
function with an unbounded invariant Fatou component.

\begin{corollary}\label{characterization}
An irrational number is Brjuno if and only if it is realized by
an entire function of finite lower order with finitely many critical
points.
\end{corollary}
\begin{proof}
If $\alpha$ is Brjuno, then it is realized by $E_\lambda$, which has order
one and no critical points. The converse is
Theorem~\ref{negative}\ref{neg:critical}.
\end{proof}

We do not know whether a non-Brjuno angle can occur in finite order if we
allow infinitely many critical points. Section~\ref{questions} contains
this question and others.

\begin{theorem}[Growth along a sequence]\label{positive}
Fix any function $\omega\colon[1,\infty)\to(0,\infty)$ tending to infinity.
There is a dense $G_\delta$ set $\mathcal G_\omega\subset(0,1)$ consisting
of irrational numbers and containing all numbers of bounded type such that
each $\alpha\in\mathcal G_\omega$ is realized by a transcendental entire
function $f$ without critical points whose Siegel disk at $0$ is
unbounded and whose maximum modulus satisfies
\begin{equation}\label{slow}
 \log M(R_j,f)\le R_j^{\omega(R_j)}
 \qquad\text{for some sequence } R_j\to\infty.
\end{equation}
\end{theorem}

Bounded type means that the partial quotients are bounded. For every
Diophantine angle, Herman's theorem already gives an example, since
$\log M(r,E_\lambda)=O(r)$. The point of Theorem~\ref{positive} is
that \eqref{slow} holds for a residual set of angles, including
non-Brjuno angles (see Section~\ref{arithmetic}).
By Theorem~\ref{negative}\ref{neg:meagre} with $\Psi(r)=\exp(r^{\omega(r)})$,
a residual set of angles in $\mathcal G_\omega$ forces every realizing map to
exceed this same bound at arbitrarily large radii.

For Theorem~\ref{positive} we need no protrusions. By a theorem of Zhang
\cite{Z}, the boundary of a bounded-type Siegel disk of a polynomial
contains a critical point, so it leaves every disk that is free of
critical points. Here the interpolation of Section~\ref{escape} serves to
change the rotation number slightly. What we gain is control of the
growth, because we choose the next radius after we have approximated the
logarithm of the derivative by a polynomial. The price is that we cannot
prescribe the angle. The interval of allowable angles depends on the
polynomial just constructed at a bounded-type angle, and there is no
guarantee that a given irrational lies in all these intervals.

\subsection{Organization of the paper}

Both parts use the straightening lemma for stopped orbits in
Section~\ref{pullback}. Part~\ref{part:rotation} proves Theorem~\ref{thm}. In
Section~\ref{geometry} we state one step of the construction as
Proposition~\ref{onestep} and deduce the theorem from it. To prove the
proposition, we match successive protrusions where the old dynamics must be
retained (Section~\ref{routingsection}), open them with arbitrarily small
distortion (Section~\ref{openingsection}), and straighten the resulting map
(Section~\ref{straightening}). Appendix~\ref{topology} contains ingredients from
planar topology needed in the proofs.

In Part~\ref{part:growth} we prove Theorem~\ref{negative} in
Section~\ref{restrictions} and Theorem~\ref{positive} in
Sections~\ref{deformation}--\ref{positiveproof}. Section~\ref{arithmetic}
describes some of the rotation numbers in $\mathcal G_\omega$, and
Section~\ref{questions} collects open questions.

\step{Dependence on recent results}
For bounded disks Theorem~\ref{negative}\ref{neg:half} uses
\cite{DudkoLuoZhang,BuffCheritatRoesch} or \cite{Geyer}.
Part~\ref{neg:critical} and Corollary~\ref{characterization} use
\cite{Geyer}. Both constructions, part~\ref{neg:meagre}, the unbounded
case of~\ref{neg:half} and Corollary~\ref{hyper} are independent of these
preprints.

\step{Notation}
We write $\D_r=\{z:|z|<r\}$, $\D=\D_1$, $\T=\partial\D$, and
$\norm{g}{r}=\sup_{\D_r}|g|$. A set in place of $r$ denotes the supremum
on that set. We denote Taylor coefficients by $[z^n]g$.

\section{The stopped pullback}\label{pullback}
\markright{The stopped pullback}

In both parts of the paper we change a holomorphic map in a thin annulus
around a rotation domain and then straighten the resulting quasiregular
map. Orbits can return to the annulus infinitely often, so the distortion
along an orbit need not be bounded. But we need the new map only on a
bounded set $V$, and we stop each orbit when it leaves $V$. In both cases
an orbit that enters the annulus leaves $V$ after a bounded number of steps.

A conformal structure is given by its Beltrami coefficient $\nu \in L^\infty$
with $\|\nu\|_\infty < 1$, where $\nu \equiv 0$
represents the standard structure. The pointwise dilatation of the structure
is given almost everywhere by
\[
 K_\nu(z)=\frac{1+|\nu(z)|}{1-|\nu(z)|}.
\]
By the dilatation of a conformal structure or a quasiregular map on a
measurable set we mean its maximal dilatation on that set, the essential
supremum of its pointwise dilatation there.

A quasiregular map that is nonconstant on
each component of its domain is locally the composition of a quasiconformal and
a holomorphic map. So preimages of null sets are null sets, and the map pulls
conformal structures back to conformal structures.

\begin{lemma}[Stopped pullback]\label{stopped}
Let $W\subset V$ be open subsets of $\C$. Let $Q\colon V\to\C$ be
quasiregular and nonconstant on each component of $V$, with $Q(W)=W$, and
let $\nu$ be a $Q$-invariant conformal structure on $W$ of dilatation at
most $K_0$. Let $S\subset V\setminus W$ be a measurable set such that $Q$
has dilatation at most $K_1$ on $S$ and dilatation one almost everywhere
on $V\setminus(W\cup S)$. Suppose that every orbit that visits $S$ enters
$W$ or leaves $V$ at most $M$ steps after its first visit to $S$.

Then there is a conformal structure $\nu_*$ on $\C$ of dilatation at most
$K_0K_1^M$ that is equal to $\nu$ on $W$ and satisfies $Q^*\nu_*=\nu_*$
almost everywhere on $V$. If a quasiconformal homeomorphism $\varphi$ of
$\C$ maps $\nu_*$ to the standard structure, then
$\varphi\circ Q\circ\varphi^{-1}$ is holomorphic on $\varphi(V)$.
\end{lemma}

\begin{proof}
Extend $\nu$ by the standard structure to $\C\setminus V$. For
$z\in\C$ let $n(z)$ be the least $n\ge0$ such that
$Q^n(z)\in W\cup(\C\setminus V)$, with $n(z)=\infty$ if there is no such
$n$. So we stop the orbit when it leaves $V$. If $n=n(z)$ is finite, put
\[
 \nu_*(z)=\big((Q^n)^*\nu\big)(z).
\]
If $n(z)=\infty$, let $\nu_*(z)$ be the standard structure. The sets
$\{n(z)=n\}$ are Borel sets, so $\nu_*$ is measurable.

On $W$ the structure is equal to $\nu$ and therefore invariant. If
$z\in V\setminus W$ and $n(z)$ is finite, then $n(Q(z))=n(z)-1$, and the
definition gives $Q^*\nu_*=\nu_*$ at almost every such point. If
$n(z)=\infty$, then the orbit of $z$ never visits $S$, by hypothesis.
So $Q$ has dilatation one at almost every such $z$ and preserves the
standard structure there.

To estimate the dilatation at $z$, suppose that $n(z)$ is finite. The
steps at points outside $S$ do not contribute, almost everywhere. All
visits to $S$ before the time $n(z)$ occur among the $M$ steps that begin
with the first visit. The dilatation is therefore at most $K_0K_1^M$.

If $\varphi$ maps $\nu_*$ to the standard structure, then the quasiregular
map $\varphi\circ Q\circ\varphi^{-1}$ preserves the standard structure
almost everywhere on $\varphi(V)$. Hence it is holomorphic by Weyl's lemma.
\end{proof}

The measurable Riemann mapping theorem \cite{BF,A} gives a unique
quasiconformal homeomorphism $\varphi$ that maps $\nu_*$ to the standard
structure and is \emph{normalized} by fixing $0$, $1$ and $\infty$.
By compactness, as the dilatation of $\nu_*$ tends to one, both $\varphi$
and $\varphi^{-1}$ converge locally uniformly to the identity.

\clearpage
\paperpart{Prescribing the rotation number}\label{part:rotation}

\section{Configurations and the inductive step}\label{geometry}

Fix an irrational $\alpha$ for all of Part~\ref{part:rotation}.
In turns, write $\ee(t)=\exp(2\pi\ii t)$, $Tt=t+\alpha$ on $\Cyl$, and
$\rad w=\lambda w$. All Jordan domains below are bounded. For a Jordan
domain $B$ and an embedding $H$ of $\clD$, define the exterior set by
\[
 E_B(H)=\{t\in\Cyl:H(\ee(t))\notin\overline B\}.
\]
Its components are the \emph{exterior arcs} of $B$. Distances and lengths
on $\Cyl$ are measured in turns. The nearest-point cells of a finite set of
angles are bounded by the midpoints of its gaps. We call these midpoints
\emph{ties}.

\subsection{Admissible configurations}

\begin{figure}[htbp]
\centering
\begin{tikzpicture}[x=.655cm,y=.655cm,font=\footnotesize,ink]
 \def\oldboundary{
   (5.35,.12)
   .. controls (5.35,.56) and (3.01,.15) .. (1.94,.56)
   .. controls (1.60,.69) and (2.85,1.57) .. (2.36,1.68)
   .. controls (1.97,1.77) and (1.36,.81) .. (.65,.92)
   .. controls (-.26,1.06) and (-.94,2.05) .. (-1.42,1.91)
   .. controls (-1.93,1.76) and (-.84,1.17) .. (-1.54,.75)
   .. controls (-2.12,.40) and (-3.98,.94) .. (-3.98,.42)
   .. controls (-3.98,.02) and (-2.05,.14) .. (-1.85,-.33)
   .. controls (-1.68,-.73) and (-3.03,-1.23) .. (-2.56,-1.51)
   .. controls (-2.09,-1.79) and (-1.27,-.98) .. (-.48,-.95)
   .. controls (.16,-.93) and (.81,-2.10) .. (1.34,-1.90)
   .. controls (1.80,-1.73) and (.98,-1.04) .. (1.60,-.67)
   .. controls (2.52,-.12) and (5.35,-.35) .. (5.35,.12) -- cycle}
 \begin{scope}
 \fill[accent!12] \oldboundary;
 \draw[ink!70] (0,0) ellipse (4.58 and 2.32);
 \draw[ink!85,dashed] (0,0) ellipse (3.30 and 1.63);
 \draw[ink,densely dotted,thick] (0,0) ellipse (1.28 and .65);
 \draw[accent,semithick] \oldboundary;
 \begin{scope}[even odd rule]
  \clip (-5,-2.4) rectangle (5.6,2.4)
                      (0,0) ellipse (3.30 and 1.63);
  \draw[accent,line width=1.6pt] \oldboundary;
 \end{scope}
 \fill (0,0) circle (1.2pt) node[below] {$0$};
 \node at (-.74,.12) {$A$};
 \node at (.40,1.27) {$B$};
 \node at (.40,1.97) {$C$};
 \node[accent] at (1.75,.03) {$\Om$};
 \foreach \q in {(5.35,.12),(4.05,.35),(3.82,-.245),(2.36,1.68),(-1.42,1.91),
   (-3.98,.42),(-2.56,-1.51),(1.34,-1.90)}{\fill \q circle (1.5pt);}
 \node[right] at (5.37,.10) {$p$};
 \draw[ink,thin] (4.94,.38) -- (5.10,1.05) node[above] {$H(\ee(J))$};
 \node at (0,-3.35) {(a)};
 \end{scope}
 \begin{scope}[shift={(11.9,0)}]
 \fill[accent!12] \oldboundary;
 \draw[ink!70] (0,0) ellipse (5.75 and 2.92);
 \draw[ink!85,dashed] (0,0) ellipse (4.58 and 2.32);
 \draw[ink,densely dotted,thick] (0,0) ellipse (3.30 and 1.63);
 \draw[accent,line width=1.2pt] \oldboundary;
 \foreach \a/\b/\c/\d in {
   {(5.30,.22)}/{(5.42,.62)}/{(4.85,.95)}/{(4.95,1.28)},
   {(5.35,.08)}/{(5.85,.06)}/{(6.0,.16)}/{(6.55,.02)},
   {(5.28,-.06)}/{(5.42,-.45)}/{(4.85,-.75)}/{(5.0,-1.12)},
   {(2.40,1.64)}/{(2.75,1.75)}/{(2.95,2.05)}/{(3.35,2.05)},
   {(2.25,1.68)}/{(2.25,1.95)}/{(2.55,2.15)}/{(2.45,2.42)},
   {(-1.36,1.90)}/{(-1.30,2.12)}/{(-1.55,2.25)}/{(-1.40,2.55)},
   {(-1.52,1.86)}/{(-1.85,1.95)}/{(-1.95,2.18)}/{(-2.25,2.35)},
   {(-3.94,.50)}/{(-4.35,.62)}/{(-4.45,.85)}/{(-4.88,.80)},
   {(-3.96,.36)}/{(-4.40,.28)}/{(-4.70,.12)}/{(-5.12,.22)},
   {(-2.62,-1.48)}/{(-2.95,-1.62)}/{(-3.1,-1.85)}/{(-3.55,-1.86)},
   {(-2.48,-1.54)}/{(-2.50,-1.85)}/{(-2.8,-2.05)}/{(-2.72,-2.33)},
   {(1.28,-1.90)}/{(1.20,-2.15)}/{(1.45,-2.35)}/{(1.30,-2.62)},
   {(1.44,-1.86)}/{(1.75,-1.98)}/{(1.95,-2.25)}/{(2.35,-2.32)}}{
  \draw[accent,double=accent!12,double distance=1.1pt,line width=.45pt,line cap=round]
    \a .. controls \b and \c .. \d;
  \fill \d circle (1.5pt);}
 \begin{scope}
  \clip \oldboundary;
  \draw[accent!12,line width=2.6pt] \oldboundary;
 \end{scope}
 \fill (0,0) circle (1.2pt) node[below] {$0$};
 \node at (.40,1.30) {$\widetilde A$};
 \node at (.40,2.00) {$\widetilde B$};
 \node at (.40,2.64) {$\widetilde C$};
 \node[accent] at (1.75,.03) {$\widetilde\Om$};
 \node[right] at (6.57,.0) {$\tilde p$};
 \draw[ink,thin] (6.25,.16) -- (6.1,1.45) node[above] {$\widetilde H(\ee(\widetilde J))$};
 \node at (0,-3.35) {(b)};
 \end{scope}
\end{tikzpicture}
\caption{Two successive configurations. (a)~The rotation domain $\Om$ (shaded)
and the nested domains $A\Subset B\Subset C$. The heavy arcs of $\partial\Om$
lie outside $\overline B$. Only one of them extends beyond $\overline C$ and gives the
arc parametrized by $J$. The dots on $\partial\Om$ represent the marks, and $p$ is the
distinguished mark. (b)~After one step, thin protrusions have grown out of
$\Om$, one for each new mark, with the mark at its tip. They leave $\overline C$, and one of them leaves a
larger disk $\overline D$. Up to a homeomorphism close to the identity, $B$, $C$ and $D$ are the
new domains $\widetilde A$, $\widetilde B$ and $\widetilde C$.}
\label{domains}
\end{figure}
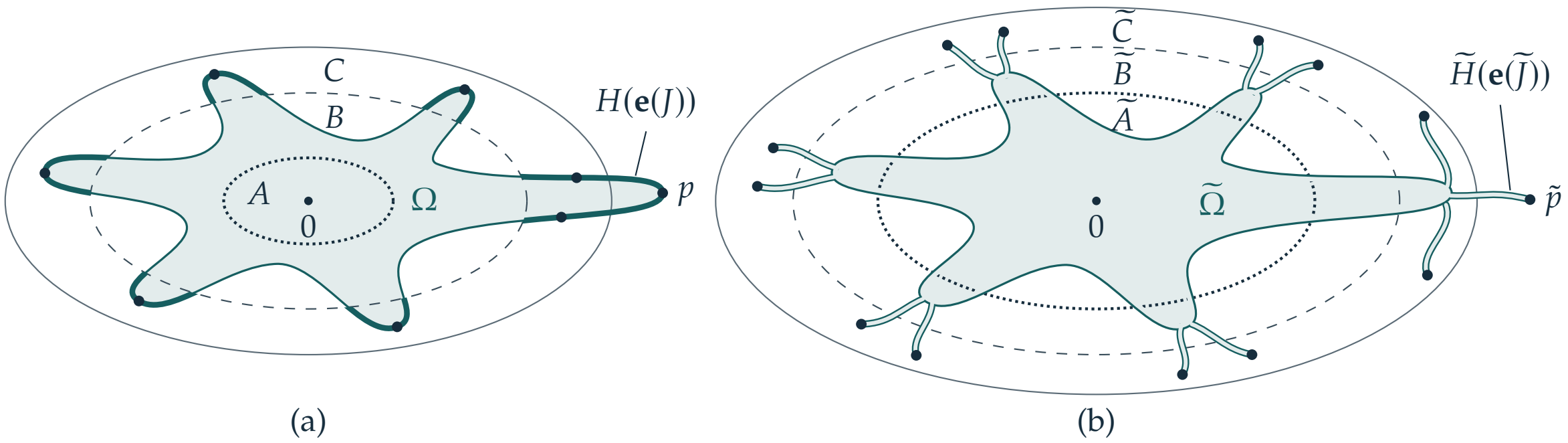

At each stage we have a map $F$ with a rotation domain $\Om$ of rotation
number $\alpha$, and three nested domains $A\Subset B\Subset C$. We will
approximate $F$ on $A$. The next map is defined on a neighborhood of
$\overline B$, up to a homeomorphism close to the identity, and $C$ takes
over the role of $B$ in the step after that. The argument of
Section~\ref{escape} requires that $\partial\Om$ leaves $\overline B$. We
control how it does so at the points of a finite orbit segment of the
rotation. We call these points marks. Figure~\ref{domains} shows two
successive stages.

\begin{definition}\label{configuration}
An \emph{admissible configuration} consists of Jordan domains
$0\in A\Subset B\Subset C$, holomorphic maps $F$ and $H$, and a finite set
of \emph{marks} $\mathcal M=\{p_0,\ldots,p_m\}\subset\Cyl$ with $p_i=T^ip_0$,
which have the following properties. We put $\Om=H(\D)$, write
$p_{-1}=T^{-1}p_0$, and let $d$ be the largest gap between
circularly consecutive marks.
\begin{properties}
\item\label{conf:H} $H$ is univalent on a neighborhood of $\clD$, and $H(0)=0$.
\item\label{conf:F} $F$ is defined and has no critical points on a
neighborhood of $\overline A\cup\bO$, and $F\circ H=H\circ\rad$ near
$\clD$. The set $\overline A\cup\bO$ is full, i.e., has connected
complement.
\item\label{conf:overlap} $B\cap\Om$ and $C\cap\Om$ are connected. The curves $\partial B$
and $\partial C$ cross $\partial\Om$ transversely in finitely many points
and are smooth near these points.
\item\label{conf:marks} We have $d<1/20$. The set $E_B(H)$ contains
$\mathcal M$ and has at least two components, each of which contains a mark. At
either endpoint of each component the unique nearest mark lies in that
component.
\item\label{conf:main} One component $I$ of $E_B(H)$, the \emph{main
exterior arc}, contains the closed $4d$-neighborhoods of $p_{-1}$ and $p_m$.
\item\label{conf:J} $E_C(H)$ is a single open interval $J$. It contains a mark $p$, the
\emph{distinguished mark}, and $\overline J$ lies in the interior of the
nearest-point cell of $p$.
\end{properties}
\end{definition}

The map $F$ is not required on all of $B$. The larger domains $B$ and $C$ are
geometric data for the next steps. By Lemma~\ref{jordan}, the sets $B\cup\Om$
and $C\cup\Om$ are Jordan domains, and property~\ref{conf:overlap} is stable under
small $C^1$ perturbations of the parametrization $H|_{\T}$.

\begin{lemma}[Initial configuration]\label{initial}
There is an admissible configuration with $\clD_2\subset A$,
$\clD_3\subset B$, $\clD_4\subset C$ and $[z^2]F\ne0$.
\end{lemma}
\begin{proof}
The map $H(w)=100(w+w^2/20)$ is univalent on $\D_2$, since $\Re H'>0$
there, and $|H|\ge95$ on $\T$. Put $F=H\circ\rad\circ H^{-1}$ near $\bO$
and $A=\D_{5/2}$. Then $[z^2]F=\lambda(\lambda-1)/2000\ne0$.

For the marks, choose $p_{-1}$ and then a large $m$ with $p_m$ close to $p_{-1}$
and $d$ as small as we like, by irrationality.

In the $H$-coordinate the curves $\partial B$ and $\partial C$ will be
smooth graphs over the unit circle and close to it. They run outside the
unit circle, except that they dip inside it over the exterior arcs. For $B$
we take one long dip that contains the closed $4d$-neighborhoods of
$p_{-1}$ and $p_m$. It begins and ends slightly beyond the first and the
last mark of a group of consecutive marks, within the cells of these two
marks. For small $d$ there are marks outside the long dip, and about each
of them we take a short dip within its cell. For $C$ we take a graph
strictly above that of $B$ with a single dip, about one mark $p$ and with
its closure in the interior of the cell of $p$. All crossings can be made
transverse. The intersections of $\Om$ with $B$ and $C$ are starlike in the
$H$-coordinate and therefore connected. The other properties hold by
construction, and $\clD_4\subset B$ since $|H|\ge95$ on $\T$.
\end{proof}

\subsection{One step}

\begin{prop}[One step]\label{onestep}
Let $(A,B,C,F,H,\mathcal M)$ be an admissible configuration, with $J$ and
$p$ as in~\ref{conf:J}. Let $\epsilon>0$ and $0<s<s'<1$, let
$K_B\subset B$ and $K_C\subset C$ be compact, and let $\Delta'$ be a round
disk. Let $L\subset J$ be a closed interval with $p$ in its interior and
\begin{equation}\label{old-sector}
 H(r\ee(t))\notin\overline C\qquad(s\le r\le1,\ t\in L).
\end{equation}
Then there is an admissible configuration
$(\widetilde A,\widetilde B,\widetilde C,\widetilde F,\widetilde H,
\widetilde{\mathcal M})$ with distinguished mark $\tilde p$ such that
\begin{assertions}
\item\label{step:close} $|\widetilde F-F|<\epsilon$ on $\overline A$ and
$|\widetilde H-H|<\epsilon$ on $\clD_{s'}$;
\item\label{step:sets} $K_B\subset\widetilde A$, $K_C\subset\widetilde B$ and
$\overline{\Delta'}\subset\widetilde C$;
\item\label{step:ray} $\tilde p$ lies in the interior of $L$, and
$\widetilde H(r\ee(\tilde p))\notin\overline{\widetilde B}$ for
$s'\le r\le1$.
\end{assertions}
\end{prop}

We will obtain $\widetilde A$, $\widetilde B$ and $\widetilde C$ from $B$,
$C$ and a large round disk $D$ by a homeomorphism close to the identity. The
proof of the proposition occupies
Sections~\ref{routingsection}--\ref{straightening}. We first show that it
implies the theorem.

\subsection{\texorpdfstring{Proof of Theorem~\ref{thm}}{Proof of Theorem 1.1}}

\begin{proof}[Proof of Theorem~\ref{thm}, assuming Proposition~\ref{onestep}]
We construct a sequence of admissible configurations
$(A_j,B_j,C_j,F_j,H_j,\mathcal M_j)$, $j\ge0$, with
\begin{equation}\label{exhaustion}
 \clD_{j+2}\subset A_j,\qquad \clD_{j+3}\subset B_j,\qquad
 \clD_{j+4}\subset C_j,\qquad \overline{A_j}\subset A_{j+1}.
\end{equation}
Let $J_j$ be the exterior arc of $C_j$ and $p^{(j)}$ its distinguished
mark. To control one radius throughout the construction, we also choose
closed intervals $L_j\subset J_j$ with $p^{(j)}$ in the interior of $L_j$.

\step{The induction}
Start with the configuration of Lemma~\ref{initial} and any such interval
$L_0$. Suppose that the configuration with index $j$ and the interval
$L_j$ are given. By compactness there are $0<s_j<s_j'<1$ such that
\[
 H_j(r\ee(t))\notin\overline{C_j}
 \qquad(s_j\le r\le1,\ t\in L_j),
\]
and we can choose them with $s_j'>1-2^{-j-1}$ and, for $j\ge1$,
$s_j'>s_{j-1}'$. Apply Proposition~\ref{onestep} with these data, with
\[
 K_B=\clD_{j+3}\cup\overline{A_j},\qquad
 K_C=\clD_{j+4},\qquad \Delta'=\D_{j+5},
\]
and with some $\epsilon_j>0$. Its second assertion gives \eqref{exhaustion}
for $j+1$. By the third assertion, $p^{(j+1)}$ lies in the interior of
$L_j$. Moreover,
$|H_{j+1}(r\ee(p^{(j+1)}))|>j+4$ for $s_j'\le r\le1$, since
$\clD_{j+4}\subset B_{j+1}$. By continuity there is a closed interval
$L_{j+1}\subset J_{j+1}\cap L_j$ with $p^{(j+1)}$ in its interior such that
\begin{equation}\label{ray-bound}
 |H_{j+1}(r\ee(t))|>j+4
 \qquad(s_j'\le r\le1,\ t\in L_{j+1}).
\end{equation}
This completes the induction.

\step{The limit maps}
We choose the $\epsilon_j$ so small that
\[
 \sum_{j\ge0}\epsilon_j<\min\big\{1,\ |[z^2]F_0|,\ |H_0'(0)|/4\big\}.
\]
Since $\norm{F_{j+1}-F_j}{\overline{A_j}}<\epsilon_j$ and
$\norm{H_{j+1}-H_j}{\clD_{s_j'}}<\epsilon_j$, the $F_j$ converge locally
uniformly on $\C$ to an entire function $f$, and the $H_j$ converge locally
uniformly on $\D$ to a function $h$ with $h(0)=0$. Cauchy's estimates on
$\D_2$ and $\D_{1/2}$ show that $[z^2]f\ne0$ and $h'(0)\ne0$. By Hurwitz's
theorem $h$ is univalent. Passing to the limit in
$F_j\circ H_j=H_j\circ\rad$ on compact subsets of $\D$, we obtain
\eqref{conjugacy}. In particular $f'(0)=\lambda$. The maps $F_j$ have no
critical points in $A_j$, so $f'$ has no zeros, again by Hurwitz's theorem.
A nonlinear polynomial has a critical point. Hence $f$ is
transcendental.

\step{The internal ray}
Take $t_*\in\bigcap_jL_j$ and put $\zeta=\ee(t_*)$. For
$s_j'\le r\le s_{j+1}'$ we obtain from \eqref{ray-bound}
\[
 |h(r\zeta)|\ge |H_{j+1}(r\zeta)|
       -\sum_{k\ge j+1}\norm{H_{k+1}-H_k}{\clD_{s_k'}}
       >j+3.
\]
These intervals cover $[s_0',1)$, so $h(r\zeta)\to\infty$ as
$r\uparrow1$. The conjugacy puts $h(\D)$ in the Siegel disk $\Delta$ at $0$.
For a conformal isomorphism $g\colon\D\to\Delta$ fixing zero,
$g^{-1}\circ h$ commutes with the irrational rotation and is therefore
linear. If its image were a proper subdisk of $\D$, then $h(\D)$ would be
bounded, contrary to the limit just proved. Hence $h(\D)=\Delta$, and
$r\mapsto h(r\zeta)$ is an internal ray.
\end{proof}

\section{Routing the paths}\label{routingsection}

In this and the next two sections we prove Proposition~\ref{onestep}.
We fix an admissible configuration and the data in the proposition.
In this section we construct the paths along which thin protrusions
will grow out of $\Om$.

Two finite segments of the same irrational rotation play different roles.
The old marks designate places where $\partial\Om$ is already outside
$\overline B$. The new marks are the bases of the protrusions. Where the
old map is retained in $B$, the conjugacy equation forces each protrusion
to follow the image of its predecessor. We can continue a path freely only
after it leaves $\overline B$. Yet the old chart may extend barely past
$\partial\Om$. To get out of $B$ within this chart, we start at each new
mark, move a small distance outwards in the $H$-coordinate, and
simultaneously move the angle most of the way to the nearest old mark.

\subsection{Old and new marks}

Write $\pi_{\mathcal M}(t)$ for the nearest mark to an angle $t$ that is not
a tie. Its distance from $t$ is at most $d/2$. The choice of the nearest
mark commutes with $T$, except close to two points.

\begin{lemma}[Nearest marks]\label{nearest}
Suppose that $t$ and $Tt$ are not ties and that $t$ has distance more than
$d$ from $p_{-1}$ and $p_m$. Then
$\pi_{\mathcal M}(Tt)=T\pi_{\mathcal M}(t)$.
\end{lemma}
\begin{proof}
The point $T\pi_{\mathcal M}(t)$ is the point of $T\mathcal M$ nearest to
$Tt$. The set $T\mathcal M$ differs from $\mathcal M$ only by having
$p_{m+1}$ in place of $p_0$. If the points of $\mathcal M$ and
$T\mathcal M$ nearest to $Tt$ are different, then the first is $p_0$ or the
second is $p_{m+1}$. The distance of this point from $Tt$ is at most $d$,
so $t$ has distance at most $d$ from $p_{-1}$ or $p_m$.
\end{proof}

If the conclusion of the lemma fails for $t$, then the shortest segment from
$t$ to $\pi_{\mathcal M}(t)$ lies in the main exterior arc $I$, by
property~\ref{conf:main}. The next lemma describes what happens on such
segments in general.

\begin{lemma}[Moving towards a mark]\label{moving}
Let $t$ be an angle that is not a tie and not an endpoint of an exterior arc
of $B$ or $C$. Consider the shortest segment from $t$ to
$\pi_{\mathcal M}(t)$.
\begin{properties}
\item\label{moving:B} If $t\in E_B(H)$, then the segment stays in $E_B(H)$.
Otherwise it contains exactly one endpoint of an exterior arc of $B$.
\item\label{moving:C} If $t\in J$, then the segment stays in $J$. If
$t\notin\overline J$ and $\pi_{\mathcal M}(t)=p$, then it contains exactly
one endpoint of $J$. If $\pi_{\mathcal M}(t)\ne p$, then it is disjoint
from $\overline J$.
\end{properties}
\end{lemma}
\begin{proof}
\ref{moving:B} Let $t$ lie in the gap between the consecutive marks
$p'$ and $p''$, in this order, and suppose that the gap is not contained in
$E_B(H)$. By~\ref{conf:marks} every exterior arc contains a mark. So the
arcs that meet the gap contain $p'$ or $p''$, and the part of the gap
outside $E_B(H)$ is a single interval $[a,b]$. The exterior arcs that end at
$a$ and begin at $b$ are distinct, since there are at least two. By
\ref{conf:marks} the nearest mark to $a$ is therefore $p'$, and the
nearest mark to $b$ is $p''$. So the midpoint of the gap lies between $a$
and $b$. If $t<a$, then $\pi_{\mathcal M}(t)=p'$ and the segment stays in the
exterior arc that ends at $a$. If $a<t$ and $\pi_{\mathcal M}(t)=p'$, then
the segment contains $a$ but not $b$. The remaining cases are symmetric.

\ref{moving:C} By~\ref{conf:J} the interval $\overline J$ lies in the
interior of the cell of $p$. The segment lies in the cell of
$\pi_{\mathcal M}(t)$, and it ends at $p\in J$ if $\pi_{\mathcal M}(t)=p$.
\end{proof}

Now choose a new orbit segment
\[
 \mathcal U=\{u_0,\ldots,u_N\},\qquad u_i=T^iu_0\quad(i\in\mathbb Z),
\]
with largest gap $d'$, which will be the set of marks of the next
configuration. We want $u_{-1}$ and $u_N$ in the interior of $L$ and
arbitrarily close to $p$, with $d'$ as small as desired. We take
$d'<1/20$ and require that $J$ contains the closed $6d'$-neighborhoods of both
points. None of the points $u_{-1},\ldots,u_{N+1}$ should be an old mark, a
tie, or an endpoint of an exterior arc of $B$ or $C$. All this is possible by
recurrence. First take $N$ large with $(N+1)\alpha$ close to zero modulo
one. The largest gap is independent of the initial point and tends to
zero as $N\to\infty$. The conditions on $u_{-1}$ and $u_N$
then leave an open interval of choices for $u_{-1}$, from which only
finitely many points have to be removed.

Before we draw the paths, we move the two endpoints of $J$ slightly. The
interval $J$ will become an exterior arc of the next domain $\widetilde B$.
So property~\ref{conf:marks} will require that the new mark nearest to each
endpoint of $J$ lies in $J$. We move each endpoint inwards to a point just
before the first new mark it encounters, a displacement of at most $d'$.
To do this we change $\partial C$ only near its two crossings with
$\partial\Om$, where its angle is a smooth function of the radius in the
$H$-coordinate. For small $d'$ the configuration stays admissible, $K_C$
stays in $C$, condition \eqref{old-sector} is preserved, and $J$ still
contains $p$ and the closed $4d'$-neighborhoods of $u_{-1}$ and $u_N$. We keep the
notation $C$ and $J$.

\subsection{The common part of the paths}

Let $b_i$ be $2\pi$ times the signed shortest displacement from $u_i$ to
$\pi_{\mathcal M}(u_i)$. For a common small $c>0$ and a common $0<\sigma<1$
put
\begin{equation}\label{path}
 a_i=c+\ii(1-\sigma)b_i,\qquad
 \gamma_i(x)=H(\ee(u_i)\exp(a_i x)),\quad 0\le x\le1 ,
\end{equation}
where $\ii=\sqrt{-1}$. Thus the angle moves the fraction $1-\sigma$ of the
way to the nearest mark. We choose $\sigma$ so small that all endpoint
angles lie in $E_B(H)$ and those of the paths heading to $p$ lie in $J$.

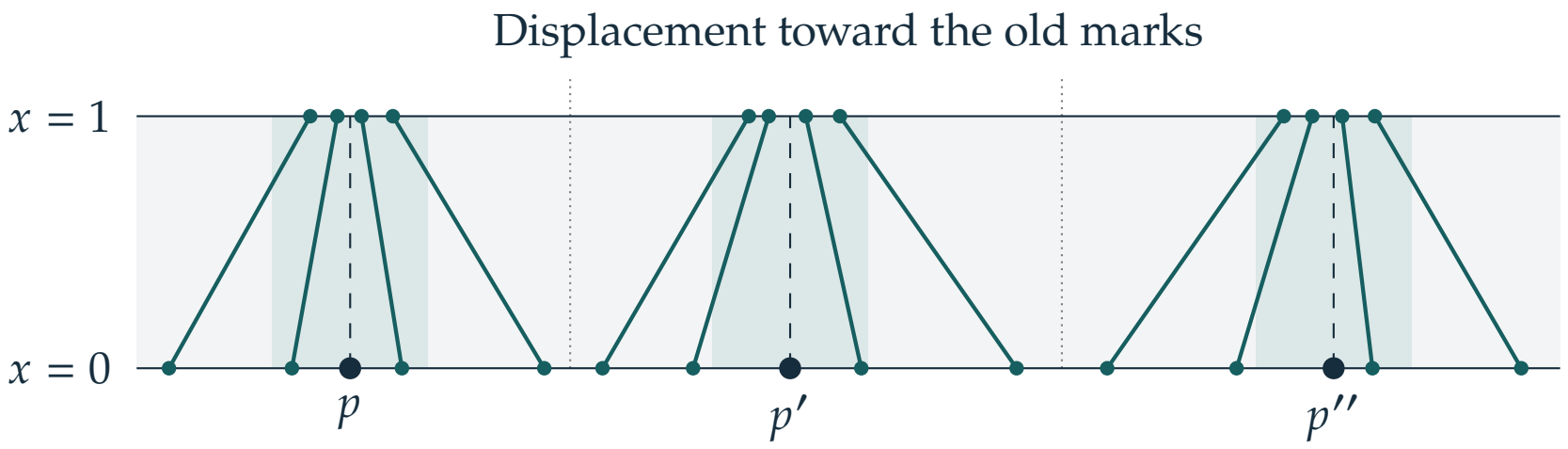
\begin{figure}[htbp]
\centering
\begin{tikzpicture}[x=.91cm,y=.77cm,font=\footnotesize]
 \fill[ink!5] (0,0) rectangle (11,2.3);
 \foreach \m in {1.65,5.05,9.25}{
  \fill[accent!15] (\m-.60,0) rectangle (\m+.60,2.3);
  \draw[ink,dashed,thin] (\m,0)--(\m,2.3);
  \fill[ink] (\m,0) circle (2.2pt);
 }
 \foreach \k in {3.35,7.15}{
  \draw[gray,densely dotted] (\k,0)--(\k,2.65);
 }
 \draw[ink] (0,0)--(11,0) (0,2.3)--(11,2.3);
 \foreach \x/\m in {.25/1.65,1.2/1.65,2.05/1.65,3.15/1.65,3.6/5.05,4.3/5.05,5.6/5.05,6.8/5.05,7.5/9.25,8.5/9.25,9.55/9.25,10.7/9.25}{
  \draw[accent,thick] (\x,0)--({.22*\x+.78*\m},2.3);
  \fill[accent] (\x,0) circle (1.45pt);
  \fill[accent] ({.22*\x+.78*\m},2.3) circle (1.45pt);
 }
 \node[below,ink] at (1.65,-.07) {$p$};
 \node[below,ink] at (5.05,-.07) {$p'$};
 \node[below,ink] at (9.25,-.07) {$p''$};
 \node[above,ink] at (5.5,2.66) {Displacement toward the old marks};
 \node[anchor=east,ink] at (-.05,0) {$x=0$};
 \node[anchor=east,ink] at (-.05,2.3) {$x=1$};
\end{tikzpicture}

\caption{A part of the collar in angle and rescaled log-radius coordinates.
The large dots are old marks in exterior arcs of $B$ (shaded). Dotted lines separate
nearest-point cells. Each new angle moves towards its nearest old mark,
stopping short of it so that paths in the same cell remain disjoint.}
\label{routing}
\end{figure}

\begin{lemma}[Common part]\label{common}
For all sufficiently small $c>0$ the paths $\gamma_0,\ldots,\gamma_N$ on
$[0,1]$ have the following properties.
\begin{properties}
\item\label{common:disjoint} They are pairwise disjoint, and their endpoints
$\gamma_i(1)$ lie outside $\overline B$.
\item\label{common:cross} Let $G$ be one of the domains $B$ and $C$. A path that starts
outside $\overline G$ stays outside. A path that starts in $G$ and ends
outside $\overline G$ crosses $\partial G$ exactly once, transversely. The
other paths stay in $G$.
\item\label{common:outside} The path $\gamma_N$ stays outside
$\overline C$. If $\pi_{\mathcal M}(u_{i+1})\ne T\pi_{\mathcal M}(u_i)$, then
$\gamma_i$ stays outside $\overline B$.
\item\label{common:match} If $i<N$ and
$\pi_{\mathcal M}(u_{i+1})=T\pi_{\mathcal M}(u_i)$, then $a_{i+1}=a_i$ and
$F\circ\gamma_i=\gamma_{i+1}$ on $[0,1]$.
\end{properties}
\end{lemma}
\begin{proof}
On $\partial\Om$, that is for $c=0$, the paths follow the segments of
Lemma~\ref{moving} and stop short of the marks. By that lemma and the choice of
$\sigma$ they have the properties in \ref{common:cross}. The crossings are
transverse, since $\partial B$ and $\partial C$ cross $\partial\Om$
transversely. Moreover, $\gamma_N$ stays outside $\overline C$, since
$u_N\in J$, and $\gamma_i$ stays outside $\overline B$ if
$\pi_{\mathcal M}(u_{i+1})\ne T\pi_{\mathcal M}(u_i)$, by the remark after
Lemma~\ref{nearest}. These properties persist for small positive $c$ by
finiteness and transversality.

To prove that the paths are disjoint, we work in the parameter plane, where
points of equal radius on two paths have the same $x$. The nearest-point map lifts to a
nondecreasing map $\widehat\pi_{\mathcal M}$ on the line with
$\widehat\pi_{\mathcal M}(t+1)=\widehat\pi_{\mathcal M}(t)+1$. For
$0\le x\le1$ the angle at the time $x$ is a combination of $t$ and
$\widehat\pi_{\mathcal M}(t)$ with nonnegative coefficients, and the
coefficient of $t$ is at least $\sigma>0$. So the interpolation strictly preserves the
circular order (Figure~\ref{routing}).

In the situation of~\ref{common:match} we have $b_{i+1}=b_i$. Hence
$a_{i+1}=a_i$, and $F\circ H=H\circ\rad$ gives
$F(\gamma_i(x))=H(\lambda\ee(u_i)\exp(a_ix))=\gamma_{i+1}(x)$.
\end{proof}

We are free to decrease $c$ before we choose any continuations. In particular
we can first fix the collar used in Section~\ref{straightening} and then
choose $c$ such that all paths $\gamma_i([0,1])$ lie in the part of the
original chart where the old map is retained.

\subsection{The free ends}

Once the paths are outside $\overline B$, we can continue them freely. We
lead them across $\partial C$ and let $\gamma_N$ grow still further for the
next step.

\begin{lemma}[Continuation]\label{continuation}
Put $\Om_c=H(\D_{e^c})$. For small $c$ the paths $\gamma_i$ extend to
smooth regular curves on an interval slightly larger than $[0,2]$, with the following
properties.
\begin{properties}
\item\label{cont:disjoint} They are pairwise disjoint, and for $x>1$ they lie
outside $\overline B\cup\overline{\Om_c}$. For a short distance past $x=1$
they are still given by \eqref{path}.
\item\label{cont:C} If $\gamma_i(1)\in C$, then $\gamma_i$ crosses
$\partial C$ exactly once for $x>1$, transversely and before $x=2$. If
$\gamma_i(1)\notin\overline C$, then $\gamma_i$ stays outside $\overline C$
for $x>1$.
\item\label{cont:D} There is a round disk $D$ containing $\overline{\Delta'}$
and $\overline C\cup\overline{\Om_c}$ such that $\gamma_N$ crosses
$\partial D$ exactly once, transversely and before $x=2$. The other paths
stay in $D$.
\end{properties}
\end{lemma}

The proof is in Appendix~\ref{topology}. By
Lemma~\ref{common}\ref{common:outside} and property~\ref{cont:C}, the whole
path $\gamma_N$ lies outside $\overline C$.

\section{Opening the rotation domain along the paths}\label{openingsection}

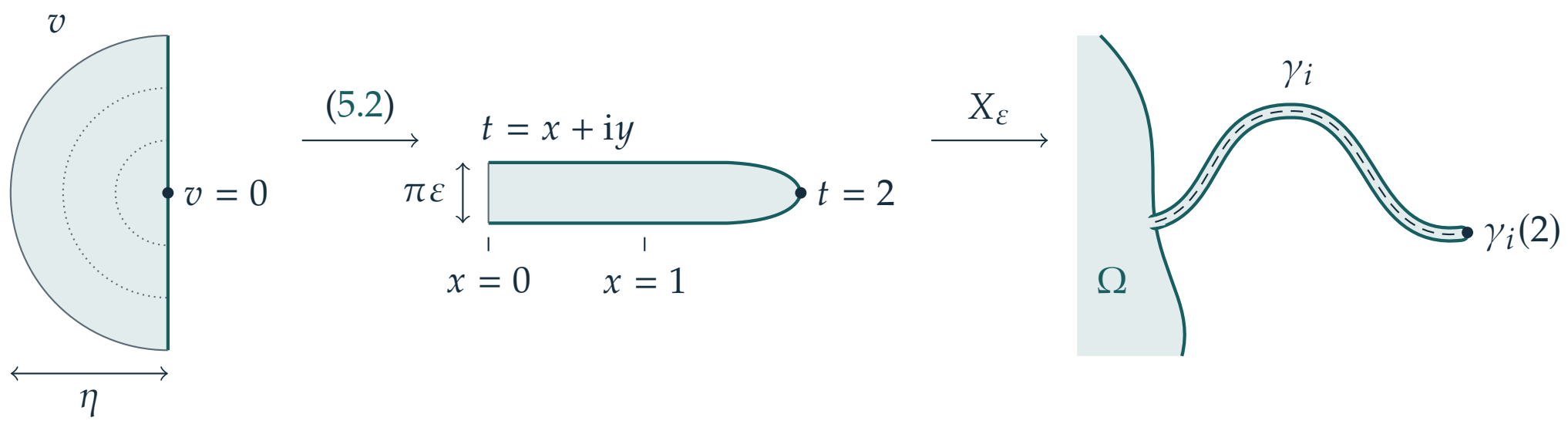
\begin{figure}[htbp]
\centering
\begin{tikzpicture}[font=\footnotesize,ink]
 \begin{scope}
  \fill[accent!12] (0,1.35) arc (90:270:1.35) -- cycle;
  \draw[ink!70,densely dotted] (0,.45) arc (90:270:.45);
  \draw[ink!70,densely dotted] (0,.90) arc (90:270:.90);
  \draw[accent,thick] (0,1.35)--(0,-1.35);
  \draw[ink!70] (0,1.35) arc (90:270:1.35);
  \fill (0,0) circle (1.4pt) node[right] {$v=0$};
  \draw[<->,thin] (0,-1.55)--(-1.35,-1.55) node[midway,below] {$\eta$};
  \node at (-.95,1.45) {$v$};
 \end{scope}
 \draw[->] (1.15,.45) -- (2.15,.45) node[midway,above] {\eqref{strip-coordinate}};
 \begin{scope}[shift={(2.75,0)}]
  \fill[accent!12] (0,.26) -- (2.05,.26) .. controls (2.5,.24) and (2.66,.12) .. (2.68,0)
     .. controls (2.66,-.12) and (2.5,-.24) .. (2.05,-.26) -- (0,-.26) -- cycle;
  \draw[accent,thick] (0,.26) -- (2.05,.26) .. controls (2.5,.24) and (2.66,.12) .. (2.68,0)
     .. controls (2.66,-.12) and (2.5,-.24) .. (2.05,-.26) -- (0,-.26);
  \draw[ink!70] (0,.26)--(0,-.26);
  \fill (2.68,0) circle (1.4pt) node[right] {$t=2$};
  \draw[thin] (0,-.38)--(0,-.50) node[below] {$x=0$};
  \draw[thin] (1.34,-.38)--(1.34,-.50) node[below] {$x=1$};
  \draw[<->,thin] (-.22,-.26)--(-.22,.26) node[midway,left] {$\pi\varepsilon$};
  \node at (.6,.52) {$t=x+\ii y$};
 \end{scope}
 \draw[->] (6.55,.45) -- (7.55,.45) node[midway,above] {$X_\varepsilon$};
 \begin{scope}[shift={(8.35,0)}]
  \fill[accent!12] (-.35,1.35) .. controls (.25,.75) and (.05,.2) .. (.12,-.25)
     .. controls (.2,-.75) and (.45,-1.0) .. (.35,-1.4) -- (-.55,-1.4) -- (-.55,1.35) -- cycle;
  \draw[accent,thick] (-.35,1.35) .. controls (.25,.75) and (.05,.2) .. (.12,-.25)
     .. controls (.2,-.75) and (.45,-1.0) .. (.35,-1.4);
  \draw[accent,double=accent!12,double distance=2.4pt,line width=.8pt,line cap=round]
     (.12,-.25) .. controls (.7,-.1) and (.55,.75) .. (1.35,.7)
        .. controls (2.0,.65) and (1.95,-.45) .. (2.75,-.35);
  \draw[accent!12,line width=2.4pt] (.0,-.27) -- (.2,-.235);
  \draw[ink,densely dashed,thin] (.12,-.25) .. controls (.7,-.1) and (.55,.75) .. (1.35,.7)
        .. controls (2.0,.65) and (1.95,-.45) .. (2.75,-.35);
  \node[accent] at (-.25,-.75) {$\Om$};
  \node at (1.35,1.02) {$\gamma_i$};
  \fill (2.80,-.34) circle (1.4pt) node[right] {$\gamma_i(2)$};
 \end{scope}
\end{tikzpicture}
\caption{The logarithmic coordinate at a base. It maps the half-disk
$|v|<\eta$, $\Re v\le0$ to a strip of width at most $\pi\varepsilon$ that ends at $t=2$, the
image of the base. The map $X_\varepsilon$ sends the strip to a thin
neighborhood of the path $\gamma_i$. The base itself goes to the tip.}
\label{strip}
\end{figure}

We now let thin protrusions grow out of $\Om$ along the paths. Near each base
we use an explicit conformal coordinate, in which a half-disk becomes a long
strip of small width (Figure~\ref{strip}). Away from the base and along the
free ends we need only a small quasiconformal modification. The construction
does not presuppose any boundary regularity of a limiting Siegel disk.

\begin{lemma}[Protrusions]\label{opening}
For each sufficiently small $\varepsilon>0$ the paths of
Section~\ref{routingsection} give a smooth embedding
$X_\varepsilon\colon\clD\to\C$ with the following properties.
\begin{properties}
\item\label{open:limit} $X_\varepsilon$ is conformal near $0$ and equal to $H$
outside small fixed neighborhoods of the bases $\ee(u_i)$. As
$\varepsilon\to0$ it converges to $H$ locally uniformly on $\D$, and its
maximal dilatation tends to one.
\item\label{open:match} There is an open neighborhood $B^+$ of $\overline B$,
independent of small $\varepsilon$, such that
\begin{equation}\label{match}
 X_\varepsilon(w)\in B^+\ \Longrightarrow\
 X_\varepsilon(\lambda w)=F(X_\varepsilon(w)),\quad |w|\le1.
\end{equation}
The points $X_\varepsilon(w)$ on the left lie in a fixed compact subset of
the old conjugacy chart.
\item\label{open:connected} The intersections of $X_\varepsilon(\D)$ with $B$,
$C$ and $D$ are connected. The curve $X_\varepsilon(\T)$ crosses
$\partial B$, $\partial C$ and $\partial D$ transversely in finitely many
points, and these curves are smooth near the crossings.
\item\label{open:arcs} The exterior set of $C$ for $X_\varepsilon$ consists of $J$
and a small interval about each $u_i\notin J$. The exterior set of $D$ is
a small interval about $u_N$. The lengths of the small intervals tend to
zero as $\varepsilon\to0$.
\item\label{open:base} If $\varepsilon\to0$ and $w_\varepsilon\to\ee(u_i)$
with $w_\varepsilon\in\clD$, then every limit point of
$X_\varepsilon(w_\varepsilon)$ lies on $\gamma_i([0,2])$.
\end{properties}
\end{lemma}

\begin{proof}
We define $X_\varepsilon$ in small patches around the bases. Outside the
patches we set $X_\varepsilon=H$. In each patch use $v=\log(w/\ee(u_i))$, with
$\Re v\le0$. Take a common patch radius $\eta>0$ so small that the
patches $|v|<\eta$ have disjoint closures,
avoid all old crossings, and are disjoint also from the patches of the extra centers
$u_{-1},u_{N+1}$. A point near $\ee(u_{-1})$ is strictly exterior to $B$ under $H$. In the
following formulas the index $i$ is fixed, $a=a_i$ and $\gamma=\gamma_i$. Set
\begin{equation}\label{strip-coordinate}
 \delta=\eta e^{-2/\varepsilon},\qquad
 t=\varepsilon\log\frac{\eta}{\delta-v}=x+\ii y .
\end{equation}
Here $\log(\eta/(\delta-v))$ is real for $v$ real and negative. Then
$|y|\le\pi\varepsilon/2$, $x\le2$, and $v=\delta-\eta\exp(-t/\varepsilon)$. The
base $v=0$ corresponds to $t=2$. For $x$
bounded away from zero on the positive side, $v$ and its first derivative in $t$ are
exponentially small.

\step{The initial part}
Let $\chi$ be a smooth real cutoff, equal to one on $|v|\le\eta/3$ and zero for
$|v|\ge2\eta/3$. Through $x=1$ we use
\begin{equation}\label{base}
 X_\varepsilon(w)=H\big(\ee(u_i)\exp(v+a\chi(v)t)\big).
\end{equation}
With $0\le\chi\le1$ the real part of the exponent
is at most $c+|a|\pi\varepsilon/2$, so
the formula is defined in the old chart for small $\varepsilon$.
In the cutoff annulus it is $C^1$ close to $H(w)$, since $t$ and its first derivative
there are $O(\varepsilon)$ with fixed $\eta$. Where $\chi=1$ it is holomorphic with
nonzero derivative. In fact, the derivative of $v/a+t$ satisfies
\[
 \Re\left(\frac{1}{a}+\frac{\varepsilon}{\delta-v}\right)>0
\]
on the convex inner half-disk, since $\Re(1/a)=c/|a|^2>0$. This holds even for
paths almost tangent to the circle. Integration on segments proves
injectivity of $v\mapsto v+at$. For this check one can
use the uncut expression on the whole inner half-disk, even beyond the part where it is
used in the chart.

\step{Free ends}
For $x>1$ we pass to
\begin{equation}\label{end}
 X_\varepsilon(w)=\gamma(x)+\ii y\gamma'(x).
\end{equation}
Make the transition by a fixed smooth cutoff in $x$ supported in the short overlap where
\eqref{path} still holds. More explicitly take the convex interpolation of the two
expressions, starting at $1$ and finishing before the end of that overlap. In the
$t$-coordinate their difference is $O(\varepsilon^2)+O(|v|)$ in value and
$O(\varepsilon)+O(|v|/\varepsilon+\delta/\varepsilon)$ in first derivatives, by Taylor
expansion. The derivatives in $x,y$ of \eqref{end} are $\gamma'(x)+\ii y\gamma''(x)$ and
$\ii\gamma'(x)$. Since $\min_{1\le x\le2}|\gamma'(x)|>0$, both on the free
end and in the interpolation the real differential in $t$ differs
from multiplication by $\gamma'(x)$ by $O(\varepsilon)$. Together
with the cutoff estimate at the base this gives maximal dilatation
$1+O(\varepsilon)$ everywhere. The coordinate $t$ is conformal. At
$w=\ee(u_i)$ it has the finite value $2$.

\step{Limits}
Points of $\clD$ that do not tend to a base converge in image to their
ordinary $H$-images. If $w_\varepsilon$ tends to the base $\ee(u_i)$, then the formulas
\eqref{base} and \eqref{end} show that all limit points of
$X_\varepsilon(w_\varepsilon)$ are of the form $\gamma_i(x)$ with
$0\le x\le2$. This proves \ref{open:limit} and \ref{open:base}, once we know
that $X_\varepsilon$ is an embedding.

\step{Global injectivity}
All estimates may depend on the fixed finite family of paths. Consider a hypothetical
sequence of double points as $\varepsilon\to0$. The positive parts of
the paths are disjoint, simple, and outside $\bO$. So the two points
of each pair tend to a common limit in $\clD$, and if this limit is a base,
the parameters $x$ have a common limit as well.

At a common positive limiting
parameter the maps in the $t$-coordinate are uniformly locally injective. On a small
rectangle about this parameter their derivatives are close to the same nonsingular
similarity, using the formulas extended to a narrow rectangle even at $x=2$. More
precisely one can restrict to $|y|\le\pi\varepsilon/2$ and extend the $x$ range
slightly, then integrate along the segment. At a common base with $x\to0$, both points
eventually use the inner formula \eqref{base}. Both $v$-coordinates tend to zero, and
the two exponents in \eqref{base} tend to zero as well. Equality of the exponentials
implies equality of the exponents. The positive-real-part estimate on the whole inner
half-disk then gives equality of the points. Elsewhere local $C^1$ convergence to $H$
suffices. This excludes double points, including boundary double points.

\step{Matching}
Let $i<N$ and suppose that $\gamma_i$ and $\gamma_{i+1}$ are matched as in
Lemma~\ref{common}\ref{common:match}. Then the two copies of \eqref{base} have
identical $v,t,a,\chi$ at $w$ and $\lambda w$, so they satisfy \eqref{match}
exactly. The part $x\ge1$ lies a positive distance outside $\overline B$ for
all small $\varepsilon$.

For $i=N$ and for the indices without a match, the entire changed patch is exterior to
$B$. Its possible limits are points of the old patch, which we choose exterior
to $\overline B$, and points of the path $\gamma_i$, which are exterior
by Lemmas~\ref{common}\ref{common:outside} and~\ref{continuation}.

It remains to consider an input outside all patches. Rotation carries each
patch onto the next one. So the successor can belong to a patch only if the
input belongs to the extra patch at $u_{-1}$, which is exterior. Thus every
remaining input and its successor use the original
chart $H$. All exclusions have positive margins, which gives $B^+$. Furthermore the part
lying in $B^+$ is inside $H(\D_{e^{c+\kappa}})$ for some arbitrarily small fixed
$\kappa>0$ within the old chart, by taking $\varepsilon$ small. This
proves \ref{open:match}.

\step{Crossings}
It remains to count the crossings of $X_\varepsilon(\T)$ with the three
curves and to prove that the intersections are connected. This is
elementary plane topology, and we give the proof of \ref{open:connected} and
\ref{open:arcs} in Appendix~\ref{topology}.
\end{proof}

\section{Straightening: proof of the inductive step}\label{straightening}

We complete the proof of Proposition~\ref{onestep}. The map to be
straightened is defined only on an open subset $V$ of the plane, a
neighborhood of $\overline B$ and of the opened rotation domain. We stop an
orbit when it leaves $V$, as in Section~\ref{pullback}. This makes it
possible to bound the total distortion along each orbit even though the
orbit can return many times to the region where the map is holomorphic.

\subsection{Order of the choices}

The interval $J$ determines how fine the new orbit segment must
be. In particular, we fix the number of new marks before choosing
the widths of the new protrusions. We proceed as follows.
\begin{enumerate}
\item Choose $\mathcal U$ and adjust $\partial C$ at the two crossings
corresponding to the endpoints of $J$.
\item Fix the approximation neighborhood of $\overline A\cup\bO$,
the collar and cutoff $\psi$ in \eqref{blend}, and the escape bound $M$.
\item Choose $\sigma$ to place the endpoint angles, then $c$ to
keep the initial paths in the region where $Q_l=F$.
\item Continue the paths and choose $D$ as in Lemma~\ref{continuation}.
Fix the patch radius $\eta$, then $B^+$ using
the positive margins in the matching and escape arguments.
\item Take $\varepsilon$ small and $l$ large to control the errors
and the dilatation. Finally take $\tau<1$ in \eqref{new-data} close enough to one to
preserve the crossings and the strict inequalities.
\end{enumerate}

\subsection{Approximation and interpolation}

The compact set $\overline A\cup\bO$ is full and connected. Choose a simply connected
neighborhood inside the region where $F$ is holomorphic with $F'\ne0$. For instance use
a sufficiently close exterior equipotential of the full continuum. On the closure of a
slightly smaller such neighborhood, use Runge's theorem to approximate $\log F'$ by
polynomials $g_l$, and take the primitives $P_l$ of $\exp g_l$ vanishing at zero. Then
$P_l'\ne0$ everywhere and $P_l\to F$ in $C^1$ on a fixed neighborhood of $\overline
A\cup\bO$. For convergence of the primitives use integration along paths from zero of
uniformly bounded length on compact subsets of the chosen connected neighborhood.

Choose a thin outer collar of the old circle in the $H$-coordinate. Use a smooth
function $\psi$ equal to one on $H(\clD)$ and through the inner part of the collar,
falling to zero before its outer edge. All this lies in the approximation neighborhood.
Take
\begin{equation}\label{blend}
 Q_l=P_l+\psi(F-P_l),
\end{equation}
with the product extended by zero. Thus $Q_l$ is a local quasiconformal homeomorphism
of the plane, with maximal dilatation tending to one, by $C^1$ approximation and the derivative lower
bound on the collar. It is holomorphic outside the transition collar. We make these collar
choices before fixing the small parameter $c$ in \eqref{path}. In particular $c$ and
then $\varepsilon$ are small enough that $Q_l=F$ on all the possible inputs in
\eqref{match}.

Set $X=X_\varepsilon$. On the open set $V=B^+\cup X(\D)$ define
\[
 Q=Q_l\quad\text{on } B^+,\qquad
 Q=X\circ\rad\circ X^{-1}\quad\text{on } X(\D).
\]
The definitions agree by \eqref{match}. We may take $B^+$ bounded and as close to
$\overline B$ as desired. On $X(\D)$ and on $B^+$ the map $Q$ is a local
homeomorphism, and this is all that we use. We do not claim that it is
injective on $B^+$.

\subsection{Uniform escape from the collar}

A closed angular subinterval of positive length inside $I$ has $H$-image a positive
distance outside $\overline B$. By taking the closed collar thin enough and $B^+$ sufficiently
close to $\overline B$, we can ensure that the images of this
subinterval at every radius in the collar stay a fixed positive
distance from $B^+$. Every angle visits the
interior of this subinterval under one of $T^k$, $0\le k\le M$, for some finite $M$, by
compactness and minimality. Thus the $F$-orbit of any point of the transition collar
reaches the exterior of $B^+$ with a fixed positive margin in at most $M$ steps. These
iterates are taken in the old conjugacy chart, where the radius is constant. Choose the
collar thin enough at the outset, using a slightly larger available chart for
comparison.

On a fixed neighborhood of the closed collar we have $Q_l\to F$ uniformly. Since the
collar is compact and $F$ preserves each of its coordinate circles, induction gives
uniform convergence $Q_l^k\to F^k$ on it for $0\le k\le M$. Consequently the same finite
escape conclusion holds for $Q_l$ for large $l$. For $Q$ the conclusion is that, after
any first visit to the transition region, in at most $M+1$ steps the orbit has either
left $V$ or entered $X(\D)$. Until one of those events it is an orbit of $Q_l$ in $B^+$.
This bound is independent of the length of the preceding orbit, and of sufficiently
small $\varepsilon$. We do not claim that it is uniform from one induction
step to the next.

\subsection{The new configuration}

We apply Lemma~\ref{stopped} with $W=X(\D)$, with $\nu$ the image of the
standard structure under $X$, and with $S$ the part of the transition collar in
$V\setminus W$. On $W$ the map $Q$ is conjugate by $X$ to a rotation, so
$\nu$ is invariant. Outside $W\cup S$ the map $Q$ is holomorphic. By the escape bound,
the lemma gives an invariant structure of dilatation at most
\[
 K(X)\,K(Q_l)^{M+1}.
\]
This bound tends to one as $\varepsilon\to0$ and $l\to\infty$. Let
$\varphi$ be the normalized homeomorphism that maps this structure to the standard structure.
Then $\varphi$ and $\varphi^{-1}$ converge to the identity locally
uniformly.

For $\tau<1$ close to one, chosen after $\varepsilon$ and $l$, define the new
configuration by
\begin{equation}\label{new-data}
\begin{gathered}
 \widetilde F=\varphi\circ Q\circ\varphi^{-1},\qquad
 \widetilde H(w)=\varphi(X(\tau w)),\qquad
 \widetilde{\mathcal M}=\mathcal U,\\
 \widetilde A=\varphi(B),\qquad \widetilde B=\varphi(C),\qquad
 \widetilde C=\varphi(D).
\end{gathered}
\end{equation}
Its distinguished mark will be $\tilde p=u_N$. We verify the
properties of Definition~\ref{configuration} and the assertions of
Proposition~\ref{onestep}.

\step{Properties \ref{conf:H} and \ref{conf:F}}
By Lemma~\ref{stopped} the map $\widetilde F$ is holomorphic on
$\varphi(V)$. It is locally injective, so it has no critical points. The map
$\varphi\circ X$ is holomorphic and univalent on $\D$, since $\varphi$ maps
$\nu$ to the standard structure. Hence $\widetilde H$ is univalent on a neighborhood of
$\clD$, and $\widetilde H(0)=0$. The definition of $Q$ on $X(\D)$ gives
$\widetilde F\circ\widetilde H=\widetilde H\circ\rad$ near $\clD$. Put
$\widetilde\Om=\widetilde H(\D)$. The closures of $\widetilde A$ and
$\widetilde\Om$ lie in $\varphi(V)$. Their union is full by Lemma~\ref{jordan} and
the next step.

\step{Property \ref{conf:overlap}}
By Lemma~\ref{opening}\ref{open:connected} the domain $X(\D)$ has connected
intersections with $B$, $C$ and $D$, and its boundary crosses the three
boundary curves transversely. By Lemma~\ref{jordan} this remains true
for $X(\D_\tau)$ if $\tau$ is close to one. The homeomorphism $\varphi$ preserves
connectedness. Near the new crossings, which lie in $X(\D)$, it is a smooth
diffeomorphism, since $\varphi=(\varphi\circ X)\circ X^{-1}$ there. So
$\varphi$ also preserves smoothness and transversality at the crossings. This proves the
property for $\widetilde B$ and $\widetilde C$, and it shows that
$\widetilde A\cap\widetilde\Om$ is connected with transverse crossings.

\step{Properties \ref{conf:marks}--\ref{conf:J}}
We first consider the exterior sets for $X$ in place of $\widetilde H$. By
Lemma~\ref{opening}\ref{open:arcs}, the exterior set of $C$ consists of $J$
and a small interval about each new mark outside $J$. For small $\varepsilon$
each small interval is contained in the cell of its mark. The interval $J$
contains $u_N$ and the closed $4d'$-neighborhoods of $u_{-1}$ and $u_N$, and
the new mark nearest to each of its endpoints lies in $J$, by the choice of
the endpoints. There is at least one new mark outside $J$, since
$|J|\le d<1/20$ and $d'<1/20$. The exterior set of $D$ is a small interval
about $u_N$, with its closure in the interior of the cell of $u_N$. All these conditions are strict
inequalities, so they persist for $X(\tau\,\cdot)$ if $\tau$ is close to
one. Since $\varphi$ is a homeomorphism, they give
properties \ref{conf:marks}--\ref{conf:J} for the new configuration. Its main exterior
arc is close to $J$.

\step{Assertions \ref{step:close} and \ref{step:sets}}
On a fixed neighborhood of $\overline A$ we have $Q=Q_l$, and $Q_l\to F$
uniformly by \eqref{blend}. Hence $\widetilde F\to F$ uniformly on
$\overline A$ as $\varepsilon\to0$ and $l\to\infty$. If also $\tau\to1$,
then $\widetilde H\to H$ on every compact subset of $\D$, by
Lemma~\ref{opening}\ref{open:limit}. The second assertion holds if
$\varphi^{-1}$ is sufficiently close to the identity on
$K_B\cup K_C\cup\overline{\Delta'}$.

\step{Assertion \ref{step:ray}}
The point $\tilde p=u_N$ lies in the interior of $L$ by the choice of
$\mathcal U$. We claim that for all sufficiently small $\varepsilon$
\begin{equation}\label{long-ray}
 X_\varepsilon(r\ee(u_N))\notin\overline C
 \qquad(s\le r\le1).
\end{equation}
Otherwise there are sequences $\varepsilon\to0$ and $r\to r_*\in[s,1]$ for which this
fails. If $r_*<1$, then local uniform convergence gives
$H(r_*\ee(u_N))\in\overline C$, contrary to \eqref{old-sector}. If
$r_*=1$, then Lemma~\ref{opening}\ref{open:base} gives a point of
$\gamma_N([0,2])$ in $\overline C$, but the whole path $\gamma_N$ lies outside
$\overline C$.

Choose $\tau>s/s'$. For $s'\le r\le1$ we then have $s<\tau r<1$. By
\eqref{long-ray}, $\widetilde H(r\ee(u_N))=\varphi(X(\tau r\ee(u_N)))$
lies outside $\varphi(\overline C)$, which is the closure of
$\widetilde B$. This completes the proof of Proposition~\ref{onestep} and of
Theorem~\ref{thm}.\qed

\medskip
The paths in this construction can be arbitrarily close together. Their
separation controls the widths of the protrusions and the accuracy needed
in the surgery. The construction therefore gives no bound on $M(r,f)$.

\clearpage
\paperpart{Growth of the realizing function}\label{part:growth}

\section{\texorpdfstring{Growth restrictions: proof of Theorem~\ref{negative}}{Growth restrictions: proof of Theorem 1.2}}\label{restrictions}

Theorem~\ref{thm} allows us to prescribe any irrational angle. How much
of this freedom remains if we also prescribe an upper bound on the growth
of $f$? We first consider a fixed bound on all sufficiently large circles.

\begin{proof}[Proof of Theorem~\ref{negative}\ref{neg:meagre}]
Let $\Theta(r)>r$ be increasing for $r>0$, and write $\Theta_n$ for its
$n$th iterate. Cremer \cite[pp.~186--187, Satz]{Cremer1948} proved that an
entire function $f$ fixing $0$ with multiplier $\lambda\in\T$ and
linearizable there must be linear if, for every sufficiently large $r$,
\[
 M(r,f)<\Theta(r)
 \quad\text{and}\quad
 \liminf_{n\to\infty}|\lambda^n-1|\,\Theta_n(r)^{\log r}=0.
\]
Given the bound $\Psi$, take
\[
 \Theta(r)=r+1+\max\{\Psi(\ell):\ell\in\mathbb N,\ 1\le\ell\le\lceil r\rceil\}.
\]
If $M(r,f)\le\Psi(r)$ for all large $r$, then
$M(r,f)\le M(\lceil r\rceil,f)<\Theta(r)$ for all large $r$.
For each integer $r\ge2$ the liminf condition defines a $G_\delta$
set of multipliers containing all roots of unity. Intersecting these
sets gives a dense $G_\delta$ on which the condition holds for every
real $r\ge2$, by monotonicity. Thus the angles realized under the
given bound lie in the meagre complement. The finite-order assertion
follows by taking the union over $\Psi(r)=\exp(r^m)$ with $m\in\mathbb N$.
\end{proof}

\begin{remark}
One can also prove \ref{neg:meagre} by normal families, without Cremer's
theorem. For integers $n\ge1$ and $k\ge2$ consider the angles
$\alpha\in(0,1)$, rational or not, for which there are an entire function
$f$ with $|[z^k]f|\ge1/n$ and $M(\ell,f)\le\Psi(\ell)$ for all integers
$\ell\ge n$, and a normalized univalent $h$ on $\D_{1/n}$ satisfying
\eqref{conjugacy} there. The bounds on $f$ and the distortion theorem for $h$
allow us to pass to limits, so these angles form a relatively closed subset
of $(0,1)$. It contains no rational angle $p/q$, since then $f^q=\id$ on
an open set, and $f$ would be an automorphism of $\C$. So the set is nowhere
dense. The countably many sets for all $n$ and $k$ contain every angle
realized under the bound $\Psi$.
\end{remark}

\begin{proof}[Proof of Theorem~\ref{negative}\ref{neg:half}]
In either case we claim that
\begin{equation}\label{minimum}
 \min_{|z|=r}|f(z)|\le r\qquad(r>0).
\end{equation}
First suppose the Siegel disk is unbounded and let $h$ map $\D$
conformally onto it with $h(0)=0$. The function
$t\mapsto\max_{|w|=t}|h(w)|$ is continuous on $[0,1)$, vanishes at
zero and tends to infinity as $t\uparrow1$. Choose $t$ for which
this maximum is $r$. At a point $z$ of maximum modulus on the
invariant curve $h(t\T)$ we have $|z|=r$ and $|f(z)|\le r$.

Now suppose $\alpha$ is non-Brjuno. If \eqref{minimum} fails at $r$,
choose $s<r$ sufficiently close to $r$ that
$\min_{|z|=s}|f(z)|>s$ and the level $|f|=s$ contains no critical point.
Such $s$ exist by continuity and countability of the critical values.
The component $U$ of $f^{-1}(\D_s)$ containing $0$ is compactly contained
in $\D_s$, since a neighborhood of the circle $|z|=s$ misses this
preimage. By the maximum principle the interior of each Jordan curve
in $U$ also lies in $U$. Hence $U$ is simply connected. Its boundary
is a compact regular level set, hence a finite union of smooth Jordan
curves and therefore just one such curve. As $|f|=s$ on $\partial U$,
the map $f\colon U\to\D_s$ is proper. Its degree exceeds one, since an
inverse branch mapping $\D_s$ onto $U$ in degree one would fix $0$ with
derivative of modulus one, contradicting Schwarz's lemma.

This polynomial-like restriction contains a small invariant rotation disk
in its filled Julia set. The straightening theorem \cite{DouadyHubbard} supplies a
hybrid conjugacy to a polynomial of the same degree. Its Beltrami
coefficient vanishes almost everywhere on the filled Julia set,
so the conjugacy is conformal on the rotation disk. The polynomial
would have a Siegel fixed point with the same non-Brjuno rotation
number, contrary to \cite[Theorem~I]{DudkoLuoZhang} or
\cite[Theorem~1.1]{Geyer}. This proves
\eqref{minimum}. For an earlier use of polynomial-like restrictions
in the linearization problem for entire functions see \cite{KisakaNaba}.

In both cases $g(z)=f(z)/z$ extends to a nonconstant entire function.
By \eqref{minimum}, the minimum modulus of $g$ is bounded by one on
every circle centered at $0$. Let $T(r,g)$ be the Nevanlinna characteristic.
If the lower limit of $T(r,g)/\sqrt r$ were zero, then the
Wiman--Heins theorem \cite{Heins}, in the form of
\cite[Ch.~5, Theorem~1.3, (1.13)--(1.14)]{GO}, would give a sequence of circles along
which the minimum modulus of $g$ tends to infinity. Therefore
\[
 \liminf_{r\to\infty}\frac{T(r,g)}{\sqrt r}>0.
\]
Since $g$ is entire,
$T(r,g)\le\log^+ M(r,g)=\log^+(M(r,f)/r)$, which gives \eqref{half}.
\end{proof}

\begin{lemma}\label{lower-order}
An entire function with finitely many critical points and infinite order
has infinite lower order.
\end{lemma}
\begin{proof}
Let $f$ be such a function and factor $f'=P e^g$, where $P$ is a monic
polynomial carrying all the zeros with multiplicity and $g$ is entire. If
$g$ were a polynomial, integration along radii would give finite order.
Thus $g$ is transcendental. The function
$\max_{|z|=r}\Re g-\Re g$ is nonnegative on the circle of radius $r$, so its
Fourier coefficients are bounded by its mean. For $k\ge1$ this gives
\[
 |[z^k]g|\,r^k\le 2\big(\max_{|z|=r}\Re g(z)-\Re g(0)\big).
\]
For large $r$ we have
$\min_{|z|=r}|P(z)|\ge1$, and Cauchy's estimate yields
\[
 \max_{|z|=r}\Re g(z)\le\log M(r,f')\le\log M(2r,f)-\log r.
\]
For each $k$ with $[z^k]g\ne0$ it follows that
$\log M(2r,f)\ge c_k r^k$ for all sufficiently large $r$ and some
$c_k>0$. Thus $\loword(f)\ge k$. Since $g$ is transcendental, these
$k$ are unbounded.
\end{proof}

\begin{proof}[Proof of Theorem~\ref{negative}\ref{neg:critical}]
Suppose that $f$ has finite order. By Hadamard's theorem $f'=Pe^g$ with
polynomials $P$ and $g$. So $f$ is a polynomial or a structurally finite
transcendental entire function \cite{TaniguchiRepresentation}. In both
cases it has only finitely many singular values, and
\cite[Theorem~1.1]{Geyer} excludes a non-Brjuno angle. This is a
contradiction. Hence $f$ has infinite order, and Lemma~\ref{lower-order}
completes the proof.
\end{proof}

\section{Changing the multiplier on a prescribed disk}\label{deformation}

Fix $\omega$ as in Theorem~\ref{positive}. To prove the theorem we construct
polynomials $P_j$ whose bounded-type rotation numbers $\theta_j$ converge to
$\alpha$. One step
leads from a polynomial $P$ without critical points in $\D_R$ to a
polynomial $\widetilde P$ with a nearby rotation number $\beta$ and without
critical points in a much larger disk $\D_{R_+}$. First we change the
multiplier. Lemma~\ref{local} gives a map $F$ close to $P$ on $\D_R$
with a rotation domain of rotation number $\beta$. Next we approximate
$\log F'$ on $\D_R$ by a polynomial $A$. Only then do we choose $R_+$. We
take for $\widetilde P$ the primitive of a Taylor polynomial of $e^A$ that is
accurate on $\D_{R_+}$. Since $A$ is already fixed, $\widetilde P$ is
bounded by $\exp(O(R_+^{\deg A}))$ on $\D_{R_+}$, and this is less than
$\exp(R_+^{\omega(R_+)})$ for large $R_+$. Since $\beta$ is of bounded type,
the linearization survives the small change from $F$ to $\widetilde P$ on
$\D_R$ (Lemma~\ref{stability}).

In this section we carry out the first part. The Diophantine constants
of the bounded-type angles near a given one are not uniform. We therefore
solve the problem for \emph{every} nearby multiplier.

Let $P$ be a polynomial fixing $0$ with multiplier $\lambda$ of modulus one and infinite
order. Suppose $H$ is univalent on a neighborhood of $\clD$, $H(0)=0$, $H'(0)=s>0$, and
$P(H(w))=H(\lambda w)$. Fix $0<R<\norm{H}{1}$ and an open arc $I\subset\T$ with $|H|>R$
on $\overline I$.

\begin{lemma}[Change of the multiplier]\label{local}
For each $\mu\in\T$ sufficiently close to $\lambda$, there exist
a univalent map $X$ on $\D$, of class $C^1$ on $\clD$, and a map $F$
holomorphic on a neighborhood of $\clD_R\cup X(\D)$ such that
\[
 X(0)=0,\qquad X'(0)=s,\qquad F(X(w))=X(\mu w)\quad(w\in\D).
\]
We can choose these maps so that as $\mu\to\lambda$,
\[
 \|X-H\|_{C^1(\clD)}+\|F-P\|_{C^1(\clD_R)}
       =O(|\mu-\lambda|).
\]
\end{lemma}

\begin{proof}
To obtain
control up to $\T$, we change the rotation on a slightly larger
disk and interpolate in an annulus beyond it. Choose $\kappa>0$
and $R'>R$ so that $H$ is univalent and $P(H(w))=H(\lambda w)$
on $\D_{1+3\kappa}$, and
\[
 |H(r\zeta)|>R' \qquad
 (1\le r\le1+2\kappa,\ \zeta\in\overline I).
\]
Write $\mu=\lambda e^{i\tau}$ with $\tau$ real and small.
Fix a smooth real cutoff $\chi$ equal to one on $[0,1+\kappa]$ and
zero on $[1+2\kappa,\infty)$. Set
\[
 Q(H(w))=H\big(\lambda e^{i\tau\chi(|w|)}w\big)
 \qquad (|w|<1+3\kappa)
\]
and put $Q=P$ elsewhere. These formulas agree near the outer edge.
On $W=H(\D_{1+\kappa})$ the map is conjugate to rotation by $\mu$.
It is holomorphic outside $S=H(\{1+\kappa\le|w|\le1+2\kappa\})$.
The twist $w\mapsto e^{i\tau\chi(|w|)}w$ differs from the identity
by $O(|\tau|)$ in $C^1$, so $Q$ is quasiregular with $K(Q)=1+O(|\tau|)$ and
$\|Q-P\|_{C^1(\C)}=O(|\tau|)$.

Set $V=\D_{R'}\cup W$. We claim that the orbit of every point of $S\cap V$ leaves $V$ in at
most $M$ steps, with $M$ independent of small $\tau$. By
irrationality and compactness the arcs
$\lambda^{-j}I$, $0\le j\le M$, cover $\T$ for some $M$. They still cover
it if $\lambda$ is
replaced by any sufficiently close unit multiplier. On each circle
$|w|=r$ in the annulus the multiplier $\lambda e^{i\tau\chi(r)}$
is constant and lies in this neighborhood. Thus the orbit reaches
$H(rI)$, which misses both $\D_{R'}$ and $W$.
This works even when $\mu$ is a root of unity.

We apply Lemma~\ref{stopped} to $Q$ on $V$, with the standard structure on $W$
and with $S\cap V$ in place of $S$. It gives an invariant structure
of dilatation at most $K(Q)^M=1+O(|\tau|)$ that is standard on $W$.
Let $\varphi$ be the normalized homeomorphism that maps it to the standard structure.
Its Beltrami coefficient $\nu$ satisfies $\|\nu\|_\infty=O(|\tau|)$.
For $\nu\ne0$ the normalized solutions for $t\nu/\|\nu\|_\infty$ depend holomorphically
on $t$ for $|t|<1$ \cite[Ch.~V, \S C]{A}, and they are uniformly bounded on
compact sets for $|t|\le1/2$ by quasiconformal compactness. Cauchy's
estimate in $t$, applied with $t=\|\nu\|_\infty$, gives
$\varphi=\id+O(|\tau|)$ locally uniformly.

Since $\varphi$ is conformal on $W$, we have
$\varphi'(0)=1+O(|\tau|)$. Put $\Phi=\varphi/\varphi'(0)$ and set
\[
 X=\Phi\circ H,\qquad F=\Phi\circ Q\circ\Phi^{-1}.
\]
Then $X$ is univalent on $\D_{1+\kappa}$ with $X(0)=0$ and $X'(0)=s$.
By Lemma~\ref{stopped} $F$ is holomorphic on $\Phi(V)$, and
$F(X(w))=X(\mu w)$ for $|w|<1+\kappa$.
Both $\Phi$ and $\Phi^{-1}$ differ from the identity by $O(|\tau|)$
on compact sets. For the inverse, apply the estimate for $\Phi$ on
a larger compact set containing the inverse images for small $\tau$.
Fix $R<R''<R'$. Then $\clD_{R''}\subset\Phi(V)$ for small $\tau$.
Since $Q-P=O(|\tau|)$ and $P'$ is bounded on $\clD_{R'}$, we get
$F-P=O(|\tau|)$ on $\clD_{R''}$.
Likewise $X-H=O(|\tau|)$ on
$\clD_{1+\kappa/2}$. Cauchy's estimates on the two smaller disks
give the conclusion since $|\tau|=O(|\mu-\lambda|)$.
For a root of unity $\mu$, the map $F$ has finite order on $X(\D)$,
which is compatible with its restricted domain of definition.
\end{proof}

\section{Polynomial approximation and the choice of radii}\label{approximation}

Every bounded-type angle is Brjuno, since $q_{n+1}=O(q_n)$.
For a nonlinear polynomial $P$ with a Siegel fixed point at $0$,
let $h_P$ be the normalized conformal map of a disk centered at $0$
onto the Siegel disk. The domain radius is its conformal radius at $0$.

\subsection{Stability at bounded type}

\begin{lemma}[Stability]\label{stability}
Let $\beta$ be of bounded type and $\mu=\rot{\beta}$. Let $F$ be
holomorphic on a neighborhood of $\clD_R$ with $F(0)=0$ and $F'(0)=\mu$. Let
$X$ be univalent on $\D$ with $X(0)=0$ and suppose that, for some
$0<a<1$,
\[
 X(\clD_a)\subset\D_R\quad\text{and}\quad F(X(w))=X(\mu w)\quad(|w|\le a).
\]
Let $0<a'<a$. Then there are $\eta,C>0$ such that every map $\widetilde P$
holomorphic on a neighborhood of $\clD_R$ with $\widetilde P(0)=0$,
$\widetilde P'(0)=\mu$ and $\norm{\widetilde P-F}{R}<\eta$ has a univalent
linearization $Z$ on $\D_{a'}$ with
\[
 \widetilde P(Z(w))=Z(\mu w),\quad Z(0)=0,\quad Z'(0)=X'(0),\qquad
 \norm{Z-X}{a'}\le C\norm{\widetilde P-F}{R}.
\]
\end{lemma}
\begin{proof}
We correct $X$ by Newton's method. Compare the estimates near rotations in
\cite[\S3]{ABC}. We give the short bounded-type argument to specify the
dependence on $\beta$. Start with $Z=X$ on $\D_a$. Given $Z$, put
$G=\widetilde P\circ Z-Z(\mu\,\cdot)$, and solve
\[
 v(\mu w)-\mu v(w)=G(w)/Z'(\mu w),\qquad v=O(w^2),\qquad Z_+=Z+Z'v .
\]
The right hand side vanishes to order at least two because
$\widetilde P'(0)=\mu$. At a step with a disk of radius $t$ write $\delta=\norm{G}{t}$.

For consecutive convergent denominators of $\beta$ with
$q_n\le k<q_{n+1}$, best approximation gives
$\operatorname{dist}(k\beta,\mathbb Z)\ge 1/(q_n+q_{n+1})$. Bounded type therefore gives
$|1-\mu^k|\ge c_\beta/k$. Division of the coefficient of degree
$n\ge2$ by $\mu^n-\mu$ gives, for $0<\sigma<t$,
\[
 \norm{v}{t-\sigma/2}
 \le C_\beta\delta\sum_{n\ge2}(n-1)(1-\sigma/(2t))^n
 \le C'_\beta\sigma^{-2}\delta .
\]
Cauchy's estimate bounds the $C^1$ norm of the correction $Z'v$ on
$\D_{t-\sigma}$ by $C_\beta\sigma^{-3}\delta$. Differentiating the equation for $G$
gives $\widetilde P'(Z)Z'=\mu Z'(\mu\,\cdot)+G'$. Thus the new error is
$G'v+O(|Z'v|^2)$, hence at
most $C_\beta\sigma^{-4}\delta^2$. The constants are uniform while $Z$ stays $C^1$ close to
$X$, by compact containment and Cauchy's estimate for $\widetilde P$.

At the $j$th step take
$\sigma_j=(a-a')2^{-j-1}$ and write $\delta_j$ for the error. Then
$\delta_{j+1}\le C16^j\delta_j^2$, so
$C16^{j+1}\delta_j$ decreases at least by squaring for small initial error. The
corrections sum to $O_\beta(\delta_0)$ in $C^1$. This justifies the bounds and preserves
univalence by divided differences. The derivative at zero does not change.
Since $\delta_0\le\norm{\widetilde P-F}{R}$, the limiting map on $\D_{a'}$ has
the required properties.
\end{proof}

\subsection{One approximation step}

\begin{prop}\label{one}
Let $P$ be a nonlinear polynomial with a bounded-type Siegel fixed point at $0$ of angle
$\theta$ and normalized parametrization $h$ of its Siegel disk. Assume $P'\ne0$ on $\clD_R$ and
$\norm{h}{r}<R$ for a radius $r$ strictly inside its disk of definition. Fix
$\varepsilon>0$. There is an interval $U$ about $\theta$ such that for every
bounded-type $\beta\in U$ and every sufficiently large $R_+$ there is a nonlinear
polynomial $\widetilde P$ of angle $\beta$ at $0$ with
\[
 \widetilde P'\ne0\text{ on }\clD_{R_+},\qquad
 \norm{\widetilde P-P}{R}+\norm{h_{\widetilde P}-h}{r}<\varepsilon,\qquad
  M(R_+,\widetilde P)+1\le\exp(R_+^{\omega(R_+)}).
\]
The threshold for $R_+$ can depend on $\beta$. The normalized
parametrization $h_{\widetilde P}$ is defined on a disk of radius larger than $r$.
\end{prop}

\begin{proof}
We can decrease $\varepsilon$ at the
outset so that any function within $\varepsilon$ of $P$ on $\clD_R$
retains a nonzero nonlinear coefficient.

\step{Change of the multiplier}
By Zhang's theorem \cite[Main Theorem]{Z} the Siegel boundary contains a critical point, hence a point
of modulus greater than $R$. Choose $s>r$ strictly inside the parameter disk with
$\norm{h}{s}>R$. Apply Lemma~\ref{local} to $H(w)=h(sw)$ and an arc around a point of
maximum modulus. Fix $r/s<a'<a<1$ so that $H(\clD_a)\subset\D_R$. For $\mu=\rot{\beta}$
sufficiently close to $\lambda=\rot{\theta}$ we have $X(\clD_a)\subset\D_R$, $F'\ne0$ on
$\clD_R$, and
\[
 \norm{F-P}{R}<\varepsilon/4,\qquad \norm{X(\cdot/s)-h}{r}<\varepsilon/4 .
\]
This fixes $U$.

\step{Choice of the large radius}
Now fix $\beta\in U$ of bounded type.
Approximate a holomorphic logarithm of $F'$ on $\clD_R$ by a polynomial $A$ matching its
value at zero. The primitive of $e^A$ vanishing at zero can thus be made sufficiently
close to $F$. Now choose $R_+$ as large as desired. Approximate $e^A$ by a Taylor
polynomial on $\clD_{R_+}$ within half its minimum modulus there and with enough accuracy on
$\clD_R$. Its primitive $\widetilde P$ vanishing at zero has the correct multiplier and no critical
point on $\clD_{R_+}$. We can make both approximations so accurate that
$\norm{\widetilde P-F}{R}<\varepsilon/4$ and that
Lemma~\ref{stability} gives a univalent linearization $Z$ of $\widetilde P$ on
$\D_{a'}$ with $\norm{Z-X}{a'}<\varepsilon/4$. Since $Z'(0)=X'(0)=s$ and
$a's>r$, we have $h_{\widetilde P}(w)=Z(w/s)$ on a disk of radius larger than $r$.
These estimates give the second assertion. In particular $\widetilde P$ is
nonlinear.

Finally $M(R_+,\widetilde P)\le 2R_+\exp(\norm{A}{R_+})$. Since $A$ is fixed before $R_+$,
we have $\norm{A}{R_+}=O(R_+^{\deg A})$. The desired estimate follows from
$\omega(R_+)\to\infty$.
\end{proof}

\section{\texorpdfstring{Proof of Theorem~\ref{positive}}{Proof of Theorem 1.4}}\label{positiveproof}

Proposition~\ref{one} applies to every bounded-type angle in an interval.
We cover the set $\mathcal T$ of all bounded-type angles in $(0,1)$
by such intervals at each stage. This will allow us to prescribe blocks of partial
quotients in Section~\ref{arithmetic}.

\begin{proof}[Proof of Theorem~\ref{positive}]
At level $j\ge0$ the data consist of a polynomial $P_j$ of angle
$\theta_j\in\mathcal T$, its normalized parametrization $h_j$, and a radius
$R_j$ with $P_j'\ne0$ on $\clD_{R_j}$. At level zero start with each
$\theta_0\in\mathcal T$ and
\[
 P_0(z)=\rot{\theta_0}z+z^2/10,\qquad R_0=2,\qquad r_{-1}=0.
\]
The unique critical point has modulus $5$. At a general level assume
$\norm{h_j}{r_{j-1}}<R_j$, with the initial norm interpreted as zero.
By Zhang's theorem the image of $h_j$ reaches beyond $\clD_{R_j}$.
Choose $r_j>r_{j-1}$ inside the parameter disk so that
\begin{equation}\label{reaches}
 R_j-\tfrac14<\norm{h_j}{r_j}<R_j .
\end{equation}
Apply Proposition~\ref{one} with $\varepsilon_j=2^{-j-6}$. Shrink its
interval to an open interval $U$ about $\theta_j$ with rational endpoints
and diameter at most $2^{-j}$, with closure in the preceding interval if
there is one, and in $(0,1)$ otherwise.

\step{A countable family of intervals}
Select a countable subcover of $\mathcal T$ from the initial intervals,
retaining the corresponding data. These are the roots. For every retained
interval $U$ at level $j$ and every $\beta\in U\cap\mathcal T$,
Proposition~\ref{one} gives a polynomial $P_{j+1}$ with angle $\beta$
and a radius $R_{j+1}>R_j+1$ such that $P_{j+1}'$ has no zero on
$\clD_{R_{j+1}}$ and
\begin{align}
 \norm{P_{j+1}-P_j}{R_j}+\norm{h_{j+1}-h_j}{r_j}
       &<\varepsilon_j, \label{errors}\\
 M(R_{j+1},P_{j+1})+1&\le
       \exp\big(R_{j+1}^{\omega(R_{j+1})}\big).\label{atlarge}
\end{align}
In particular $\norm{h_{j+1}}{r_j}<R_{j+1}$, so \eqref{reaches} is
available again. Choose the next intervals as above, retaining a countable
subcover of $U\cap\mathcal T$ as the children of $U$. The subcovers exist
by second countability. Intervals carrying different histories are treated
as distinct nodes.

\step{The residual set}
Let $\mathcal G_\omega$ be the intersection of the irrationals in $(0,1)$,
the union of the root intervals, and the following open sets, one for each
retained node $U$,
\[
 \big((0,1)\setminus\overline U\big)\ \cup\
 \bigcup_{V\ \mathrm{child\ of}\ U} V .
\]
All these sets contain $\mathcal T$, since the endpoints are rational.
As $\mathcal T$ is dense, $\mathcal G_\omega$ is a dense $G_\delta$.
For $\alpha\in\mathcal G_\omega$, choose a root containing $\alpha$ and
then a child containing $\alpha$ at every step. The diameter bound gives
$\theta_j\to\alpha$ along this branch.

\step{Passage to the limit}
By \eqref{errors} the maps $P_j$ converge locally uniformly on $\C$ to an
entire $f$ and $h_j$ converge locally uniformly on $\D_{r_*}$,
$r_*=\sup_j r_j$, to a normalized univalent $h$. Hurwitz's theorem applies
to $P_j'$ on each fixed disk, giving $f'\ne0$ since $f'(0)=\rot{\alpha}$.
Cauchy's estimate on $\D_2$ bounds the change in the quadratic coefficient
by $\tfrac14\sum_j\varepsilon_j<1/10$, so $f$ is nonlinear and therefore
transcendental. Passing to the limit gives \eqref{conjugacy}. Moreover,
\[
 \norm{h}{r_j}\ge R_j-\tfrac14-\sum_{k\ge j}\varepsilon_k,
 \qquad
 \norm{f-P_j}{R_j}\le\sum_{k\ge j}\varepsilon_k<1 .
\]
Here $r_*<\infty$, since an entire univalent $h$ would be affine
and would force $f$ to be linear. The first inequality gives
unboundedness of the Siegel disk. The second
and \eqref{atlarge} give \eqref{slow} for all $j\ge1$.
\end{proof}

\section{\texorpdfstring{Rotation numbers in $\mathcal G_\omega$}{Rotation numbers in G\_omega}}\label{arithmetic}

\subsection{Infinite lower order with slow growth along a sequence}

\begin{corollary}\label{hyper}
For a dense $G_\delta$ set of angles $\alpha$ satisfying
$\limsup_n(\log q_{n+1})/q_n=\infty$, there is a locally univalent
transcendental entire function realizing $\alpha$ with an unbounded
Siegel disk, infinite lower order and lower hyper-order zero,
that is,
\[
 \liminf_{r\to\infty}\frac{\log\log M(r,f)}{\log r}=\infty,
 \qquad
 \liminf_{r\to\infty}\frac{\log\log\log M(r,f)}{\log r}=0.
\]
\end{corollary}
\begin{proof}
For each integer $m\ge1$ the condition that
$(\log q_{n+1})/q_n>m$ for some $n>m$ is open and dense in the irrationals,
since one can extend any finite prefix by taking a sufficiently large
partial quotient at a later position. Intersect these conditions with
$\mathcal G_\omega$ for $\omega(r)=\log\log(r+e^e)$ and with a dense
$G_\delta$ disjoint from the meagre set of angles realizable in finite
order, using Theorem~\ref{negative}\ref{neg:meagre}. The function supplied by
Theorem~\ref{positive} then has infinite order and no critical points. By
Lemma~\ref{lower-order} it has infinite lower order. This does not use any
theorem on the necessity of the Brjuno condition.
By \eqref{slow} the second quotient at $R_j$ is bounded above by
\[
 \frac{\log\omega(R_j)+\log\log R_j}{\log R_j}\longrightarrow0 .
\]
Since the lower order is infinite, this quotient is positive for large $r$.
\end{proof}

\subsection{Blocks of bounded partial quotients}

The following criterion for membership in $\mathcal G_\omega$ uses
only that it is a $G_\delta$ containing all bounded-type numbers.

\begin{prop}\label{block}
Let $\mathcal G\subset(0,1)$ be a $G_\delta$ set containing all
numbers of bounded type. For each function
$b\colon\mathbb N\to\mathbb N$ with positive integer values there is a
nondecreasing $\Lambda\colon\mathbb N\to\mathbb N$ such that an irrational
$\alpha=[0;a_1,a_2,\ldots]$ belongs to $\mathcal G$ whenever
\begin{equation}\label{blocks}
 \max_{1\le i\le\Lambda(q_n)}a_{n+i}\le b(q_n)
 \quad\text{for infinitely many }n .
\end{equation}
\end{prop}
\begin{proof}
Write $\mathcal G=\bigcap_{m\ge1}G_m$ with each $G_m$ open in $(0,1)$,
and put $O_q=\bigcap_{m\le q}G_m$. For a nonempty prefix $\pi$ with last
denominator $q$, let $K_\pi$ consist of the numbers with this prefix and
all later digits in $[1,b(q)]$. This is the continuous image of a compact
product of finite sets, and $K_\pi\subset\mathcal T\subset O_q$.

Each closed continued fraction cylinder obtained by appending $\ell$
allowed digits to $\pi$ meets $K_\pi$. Their diameters tend uniformly to zero
with $\ell$, by the Fibonacci lower bound for the denominators. Thus for
$\ell$ large all these cylinders lie in $O_q$. There are only finitely
many prefixes with last denominator $q$, by the same growth bound and the
recurrence $q_{n+1}=a_{n+1}q_n+q_{n-1}$. Take a common length for them
and then successive maxima in $q$ to obtain $\Lambda$. Each successful block
places $\alpha$ in $O_{q_n}$. Since the corresponding $q_n$ are unbounded,
$\alpha\in\mathcal G$.
\end{proof}

\begin{corollary}[Prescribed terms of the Brjuno sum]\label{prescribed-terms}
Let $x_j>0$ and $\delta_j>0$ with $\sum_j\delta_j<\infty$. Every finite
prefix of a continued fraction extends to an angle in $\mathcal G_\omega$
for which there are indices $k_1<k_2<\cdots$ with
\[
 0\le\frac{\log q_{k_j+1}}{q_{k_j}}-x_j<\delta_j\qquad(j\ge1),
\]
and for which the other terms $(\log q_{k+1})/q_k$ have a finite sum. In
particular, $\mathcal G_\omega$ contains non-Brjuno numbers with
$(\log q_{k+1})/q_k\to0$.
\end{corollary}
\begin{proof}
In Proposition~\ref{block} take
$\mathcal G=\mathcal G_\omega$ and $b(q)=1$. At stage $j$, with
current denominator $q$, append at least
$\Lambda(q)$ ones, ending at an index $k_j$ so late that
$\log(3q_{k_j})/q_{k_j}<\delta_j$. Insert
\[
 a_{k_j+1}=\left\lceil\exp(x_j q_{k_j})\right\rceil
\]
and repeat. The resulting angle satisfies \eqref{blocks}, and the
denominator recurrence gives
\[
 0\le\frac{\log q_{k_j+1}}{q_{k_j}}-x_j
 \le\frac{\log(3q_{k_j})}{q_{k_j}}<\delta_j.
\]
For the other indices after the prefix we have $q_{k+1}\le2q_k$. The
corresponding terms have a finite sum, since the denominators grow at least
exponentially. For the last assertion take $x_j=1/j$.
\end{proof}

With $\omega$ as in the proof of Corollary~\ref{hyper}, \eqref{slow} again
gives lower hyper-order zero for the non-Brjuno angles in
Corollary~\ref{prescribed-terms}. The construction of the digits alone does
not exclude realizations of finite order. Here we obtain infinite lower order from
Theorem~\ref{negative}\ref{neg:critical}, using \cite{Geyer}.
The proof gives no quantitative estimate on the block lengths.

\section{Questions}\label{questions}

The first two questions concern the growth of the realizing functions. By
Theorem~\ref{negative}, a function of finite order that realizes a non-Brjuno
angle has lower order at least $1/2$ and infinitely many critical points.

\begin{question}\label{q:order}
Can a non-Brjuno angle be realized by an entire function of finite order?
\end{question}

\begin{remark}
The question can be phrased in terms of Taylor coefficients. Let $\rho>0$.
An irrational angle $\alpha$ is realized by an entire function $f$ with
$\log M(r,f)=O(r^\rho)$ if and only if there are an integer $k\ge2$ and
constants $C_1,C_2\ge1$ such that for every $N\ge k$ there are polynomials
\[
 P_N(z)=\lambda z+\sum_{n=2}^N a_nz^n,\qquad
 H_N(w)=w+\sum_{n=2}^N h_nw^n
\]
with $a_k=1$, $P_N(H_N(w))\equiv H_N(\lambda w)\pmod{w^{N+1}}$ and
\[
 |a_n|\le(C_1/n)^{n/\rho},\qquad |h_n|\le C_2^n\qquad(2\le n\le N).
\]
Given $f$, we conjugate it by a linear map to
normalize one nonlinear coefficient. The bounds then follow from
Cauchy's estimate on circles of radius comparable to $n^{1/\rho}$ and from
the convergence of the normalized linearization. Conversely, the solutions
need not be compatible as $N$ varies, but a diagonal subsequence converges in every
coefficient. The bounds imply the convergence of the limiting series and the
growth estimate for the first one, and every coefficient identity passes to the limit
because it involves only finitely many coefficients.

Suppose that $\alpha$ is non-Brjuno and $\rho<1/2$. Then
Theorem~\ref{negative}\ref{neg:half} shows that for every choice of $k$, $C_1$ and
$C_2$ some of these finite systems have no solution. We do not know whether
there are a non-Brjuno angle, a finite $\rho\ge1/2$ and constants $k$, $C_1$
and $C_2$ for which all these systems can be solved.
\end{remark}

For a non-Brjuno angle the functions in Theorem~\ref{thm} have infinite lower
order, since they have no critical points.

\begin{question}
How slowly can $\log\log M(r,f)/\log r$ tend to infinity for a non-Brjuno
angle if $f$ has no critical points and the Siegel disk is unbounded?
\end{question}

In Theorem~\ref{positive} we control the growth along a sequence of radii
but do not obtain access to infinity.

\begin{question}
Can one also arrange access to infinity from the Siegel disk under
\eqref{slow}, even on a smaller residual set?
\end{question}

By \cite[Theorem~1.1]{Geyer}, a function that realizes a non-Brjuno angle
has infinitely many singular values. In the proof of Theorem~\ref{thm},
the approximation of the logarithm of the derivative lets us exclude critical
points but gives no control over the finite asymptotic values.

\begin{question}
For a non-Brjuno $\alpha$, can we choose $f$ in
Theorem~\ref{thm} with a bounded set of singular values?
\end{question}

The construction also relies on extending the rotation domain
beyond successively larger disks.

\begin{question}
Can every irrational angle be
realized by a nonlinear entire function with a bounded Siegel disk?
\end{question}

Our examples also leave open the separate question of Dudko, Luo and Zhang
\cite[\S1.8.3]{DudkoLuoZhang} about bounded Siegel disks with non-Jordan
boundary.

\clearpage
\appendix
\section{Planar topology}\label{topology}
\markright{Appendix~A\enspace\textperiodcentered\enspace Planar topology}

\subsection{Unions and intersections of Jordan domains}

\begin{lemma}\label{jordan}
Let $U$ and $U'$ be Jordan domains with nonempty connected intersection.
Suppose that their boundaries cross transversely in finitely many points and
are smooth near these points. Then $U\cup U'$ and $U\cap U'$ are Jordan
domains.

Suppose in addition that $\partial U'$ is parametrized by an embedding of $\T$ that is
smooth near the crossings. Then these properties persist under perturbations of the
parametrization that are uniformly small and $C^1$-small near the crossings.
\end{lemma}
\begin{proof}
The union of two simply connected open sets with connected intersection is
simply connected. The intersection is simply connected as well, since its complement in the
sphere is the union of two closed connected sets that contain $\infty$.
By transversality, the boundary of the union and that of the intersection
are finite disjoint collections of Jordan curves. The boundary of a bounded
simply connected domain is connected, so in both cases it is a single
Jordan curve.

For the second assertion, take disjoint coordinate rectangles at the
crossings, with $\partial U$ horizontal and $\partial U'$ vertical.
A small perturbation moves the vertical arc to a graph over the same
axis. Outside the rectangles the curves have positive separation.
The perturbed arcs therefore join in the same order, on the same
sides of the fixed curve $\partial U$. In particular the boundary of the
intersection is still a single Jordan curve, so the intersection is connected.
\end{proof}

\subsection{The free ends of the paths}

\begin{proof}[Proof of Lemma~\ref{continuation}]
By Lemmas~\ref{jordan} and~\ref{common}, for small $c$ the endpoints
$\gamma_i(1)$ lie on $\partial\Om_c$ outside $\overline B$, and
$B\cup\Om_c$ and $C\cup\Om_c$ are Jordan domains.

\step{From $B$ to $C$}
The boundary of $B\cup\Om_c$ crosses $\partial C$ just twice, since $B\Subset C$
and $\partial\Om_c$ has just one arc outside $\overline C$ for small $c$,
by transversality at the endpoints of $J$. Consequently
$C\setminus(\overline B\cup\overline{\Om_c})$ is a
Jordan region between two arcs. The endpoints $\gamma_i(1)\in C$ lie on
its inner side. We trim the two ends of this region away from these
points and map the remaining Jordan quadrilateral to a rectangle. After
matching the boundary parametrizations, parallel segments give disjoint arcs
that join the endpoints to distinct points on the outer side in the same
boundary order. The exit points may all be chosen on a smooth subarc near one of the
two crossings, so smoothness of the entire boundary of $C$ is unnecessary.

\step{Beyond $C$}
The exit points and the endpoints on $\partial\Om_c\setminus\overline C$ now lie on the Jordan boundary of
$C\cup\Om_c$. In its exterior run disjoint arcs out to a larger circle, using the
annulus between the curves. Choose the round disk $D$ large enough to contain $\overline{\Delta'}$ and this circle,
stop all arcs except the one for $\gamma_N$ outside $\overline C$, and
continue $\gamma_N$ to beyond $D$. These
constructions follow by the Jordan--Sch\"onflies theorem.

\step{Smoothing}
For smooth arcs, first prescribe disjoint short smooth segments at
the starting points and exits, transverse to the respective boundaries.
In the open regions between these segments use simple polygonal paths
in disjoint thin neighborhoods of the topological arcs, and round
the corners. This permits us to prescribe the initial parametrizations, and we keep \eqref{path} for a short
distance past $x=1$.
\end{proof}

\subsection{Crossings and connectedness}

\begin{proof}[Proof of Lemma~\ref{opening}\ref{open:connected} and \ref{open:arcs}]
We use the notation of the proof of Lemma~\ref{opening}.

\step{The crossings}
Consider a transverse crossing of a path with one of the three curves at a
positive parameter $x<2$. Along $v$ purely imaginary and $x$ in a compact subinterval of
$(0,2)$, the two sides of the protrusion are the images of the graphs
\[
 y=\pm\varepsilon\arccos\big(\exp((x-2)/\varepsilon)\big).
\]
They tend to zero in $C^1$ there, so their images follow $\gamma_i$ in $C^1$.
For small $\varepsilon$ each of the two sides therefore has exactly one transverse
crossing near the given one. The
boundary near the tip remains strictly on the terminal side. There can be no further
crossings. A sequence of such crossings would have a limiting image on an old boundary
arc or on a path, by \ref{open:limit} and \ref{open:base}. But the base points and tips
have positive clearance, the patches avoid all old crossings, and we have just accounted
for both sides at every interior path crossing. This gives the exterior sets
in \ref{open:arcs}. The lengths of the small intervals tend to zero, since $v$ is
exponentially small for $x$ bounded below by a positive constant.

\step{Connectedness}
In each base patch choose a small fixed $x_0>0$ below the first
positive crossing of any curve there. Up to $x_0$ the patch stays on the same side of
each curve as its base by smallness of $\eta$ and $x_0$. For $x\ge x_0$ the parameter region
in the patch is
\[
 |y|<\pi\varepsilon/2,\qquad x<2+\varepsilon\log\cos(y/\varepsilon).
\]
For each fixed $y$ this is an interval in $x$, possibly empty
after imposing $x\ge x_0$. Near a crossing the derivative in $x$ of a local defining
function composed with the parametrization has the same strict sign
as on $\gamma_i$, uniformly for $|y|\le\pi\varepsilon/2$. Away from
these neighborhoods the path has positive clearance. So every crossing on the
interval is outwards and unique. Thus each point still
inside the Jordan domain can be joined within it to the base part by decreasing $x$ at
fixed $y$. In the base part one can continue back into the unchanged disk. For example,
in $v$ coordinates the inequality $x\le x_0$ removes just a small disk centered at
$\delta$ from the half-patch. Removing the disjoint small boundary patches from the old
parameter disk cannot disconnect its intersection with the inverse image of the Jordan
domain, since each patch is wholly on one side and paths can be detoured along its inner
semicircle. This proves that the intersections are connected.
\end{proof}

\subsection*{AI statement}
\makeatletter\renewcommand*{\toclevel@section}{0}\makeatother
\phantomsection
\addcontentsline{toc}{section}{AI statement}

Both the mathematics and the writing of this paper evolved in extended
interactions with AI, mostly with ChatGPT-6.3 Astra and some with Claude
Opus~5.6. An earlier version of the proof, with considerable human input, used
similar approximation ideas but no quasiconformal methods, and it produced
Siegel disks only for some non-Brjuno numbers. Astra suggested modifying the
construction by quasiconformal surgery to obtain Siegel disks for all irrational
rotation numbers. The subsequent writing and editing involved significant
contributions from Astra, Opus, and myself. I take full responsibility for the
correctness of the results and for their presentation.

This is the first version of the paper, and editing is ongoing.

\clearpage
\begingroup
\small\raggedright
\let\startbibliography\thebibliography
\renewcommand{\thebibliography}[1]{\startbibliography{#1}%
  \setlength{\itemsep}{4pt}\interlinepenalty=10000}
\markright{References}
\phantomsection
\addcontentsline{toc}{section}{References}
\bibliographystyle{amsalpha}
\bibliography{siegel_growth}
\endgroup

\medskip
\noindent
\begin{minipage}[t]{0.48\linewidth}
\small\raggedright
\textsc{Lukas Geyer}\\[.3ex]
Department of Mathematical Sciences\\
Montana State University\\
Bozeman, MT 59717, USA\\
\href{mailto:geyer@montana.edu}{\texttt{geyer@montana.edu}}
\end{minipage}
\end{document}